\documentclass[12pt,a4paper,twoside,reqno]{amsart}
\allowdisplaybreaks

\usepackage[all,cmtip]{xy}

\usepackage{amsmath,amscd,amsthm}
\usepackage{amssymb,amsfonts}

\usepackage{graphicx}
\usepackage[driver=pdftex,margin=3cm,heightrounded=true,centering]{geometry}
\usepackage{mathtools}
\usepackage{tensor}
\usepackage{url}
\usepackage{color}
\usepackage[colorlinks=true,linkcolor=blue,citecolor=blue]{hyperref}
\usepackage{slashed}
\usepackage[new]{old-arrows}
\usepackage{todonotes}
\usepackage{cleveref}

\numberwithin{equation}{section}   

\usepackage{graphicx}

\theoremstyle{plain}

\newtheorem{theorem}{Theorem}[section]
\newtheorem*{thm*}{Theorem}
\newtheorem{proposition}[theorem]{Proposition}
\newtheorem{lemma}[theorem]{Lemma}
\newtheorem{cor}[theorem]{Corollary}

\theoremstyle{definition}
\newtheorem{dfn}[theorem]{Definition}
\newtheorem{convention}[theorem]{Convention}
\theoremstyle{remark} 

\newtheorem{example}[theorem]{Example}

\newtheorem{remark}[theorem]{Remark}

\theoremstyle{plain}

\providecommand{\mathscr}{\mathcal} 
\IfFileExists{mathrsfs.sty}{
\usepackage{mathrsfs}}         
   {
     \IfFileExists{eucal.sty}{
        \usepackage[mathscr]{eucal}} 
   {
   }
}

\newcommand{\tens}{\otimes}
\newcommand{\Lip}{\operatorname{Lip}}

\newcommand{\sa}{{\operatorname{sa}}}
\newcommand{\ZZ}{{\mathbb{Z}}}

\newcommand{\ev}{{\operatorname{ev}}}
\newcommand{\varps}{{\varepsilon}}
\newcommand{\vertiii}[1]{{\left\vert\kern-0.25ex\left\vert\kern-0.25ex\left\vert #1 
    \right\vert\kern-0.25ex\right\vert\kern-0.25ex\right\vert}}
\newcommand{\Bvert}[1]{{\Big\vert\kern-0.25ex\Big\vert\kern-0.25ex\Big\vert #1 
    \Big\vert\kern-0.25ex\Big\vert\kern-0.25ex\Big\vert}}
\newcommand{\bvert}[1]{{\big\vert\kern-0.25ex\big\vert\kern-0.25ex\big\vert #1 
    \big\vert\kern-0.25ex\big\vert\kern-0.25ex\big\vert}}
\newcommand{\nvert}[1]{{\vert\kern-0.25ex\vert\kern-0.25ex\vert #1 
    \vert\kern-0.25ex\vert\kern-0.25ex\vert}}

\renewcommand{\leq}{\leqslant}
\renewcommand{\geq}{\geqslant}

\newcommand{\cd}{\cdot}
\newcommand{\clc}{\cdot\ldots\cdot}
\newcommand{\ot}{\otimes}

\newcommand{\op}{\oplus} 

\newcommand{\olo}{\otimes\ldots\otimes}
\newcommand{\plp}{+ \ldots +}

\newcommand{\we}{\wedge}
\newcommand{\wlw}{\wedge\ldots\wedge}

\newcommand{\ci}{\circ}

\newcommand{\ti}{\times}

\newcommand{\cc}{\mathbb{C}}

\newcommand{\al}{\alpha}
\newcommand{\be}{\beta}
\newcommand{\ga}{\gamma}
\newcommand{\Ga}{\Gamma}
\newcommand{\de}{\delta}
\newcommand{\De}{\Delta}
\newcommand{\ep}{\varepsilon}

\newcommand{\io}{\iota}

\newcommand{\la}{\lambda}
\newcommand{\La}{\Lambda}
\newcommand{\Na}{\nabla}
\newcommand{\om}{\omega}
\newcommand{\Om}{\Omega}
\newcommand{\si}{\sigma}

\newcommand{\te}{\theta}

\newcommand{\ze}{\zeta}
\newcommand{\pa}{\partial}
\newcommand{\da}{\dagger}

\newcommand{\ov}{\overline}
\newcommand{\C}[1]{\mathcal{#1}}
\newcommand{\G}[1]{\mathfrak{#1}}
\newcommand{\T}[1]{\textup{#1}}

\newcommand{\B}[1]{\mathbb{#1}}

\newcommand{\OO}[1]{\operatorname{#1}}
\newcommand{\fork}[2]{\left\{ \begin{array}{#1} #2 \end{array} \right.}

\newcommand{\ma}[2]{\left(\begin{array}{#1} #2 \end{array} \right)}
\newcommand{\pma}[1]{\begin{pmatrix} #1 \end{pmatrix}}

\newcommand{\su}{\subseteq}

\newcommand{\q}{\qquad}
\newcommand{\qq}{\qquad \qquad}
\newcommand{\qqq}{\qquad \qquad \qquad}

\newcommand{\wit}{\widetilde}

\newcommand{\inn}[1]{\left\langle #1 \right\rangle}

\newcommand{\binn}[1]{\big\langle #1 \big\rangle}

\newcommand{\sem}{\setminus}

\newcommand{\red}{\color{red}}

\newcommand{\CC}{{\mathbb{C}}}

\newcommand{\id}{{\operatorname{id}}}
\newcommand{\Dom}{\operatorname{Dom}}

\newcommand{\distq}{{\operatorname{dist}_{\operatorname{q}}}}

\makeatletter
\@namedef{subjclassname@2020}{%
  \textup{2020} Mathematics Subject Classification}
\makeatother

\begin{document}


\author{Jens Kaad}
\address{Jens Kaad, Department of Mathematics and Computer Science, University of Southern Denmark, Campusvej 55, DK-5230 Odense M, Denmark}
\email{kaad@imada.sdu.dk}

\author{David Kyed}
\address{David Kyed, Department of Mathematics and Computer Science, University of Southern Denmark, Campusvej 55, DK-5230 Odense M, Denmark}
\email{dkyed@imada.sdu.dk}




\title{Gromov-Hausdorff continuity of quantum  projective spaces}

\begin{abstract}
We study the  quantum metric structure on the quantum projective spaces discovered by Mikkelsen and the first named author, and prove that these vary continuously in the deformation parameter $q$ with respect to Rieffel's  quantum Gromov-Hausdorff distance.  In the commutative case, we show that the quantum metric structure agrees with that arising from the classical Fubini-Study metric on the underlying projective space, and thus obtain the classical metric as the limit when the deformation parameter tends to one.
\end{abstract}

\maketitle

\tableofcontents

\section{Introduction}
Over the past 50 years, a vast landscape of non-commutative theories based on operator algebras have emerged,  including the theory of quantum groups, non-commutative geometry, free probability and quantum metric spaces. Each provides a powerful non-commutative generalisation of a classical point-set based theory, and the present paper focuses on the metric aspects of this overarching research programme, which was formalised by Rieffel's theory of compact quantum metric spaces. The ideas of Rieffel are very much inspired and motivated by the approach of Connes to non-commutative geometry where metrics on state spaces also play a prominent role, see \cite{Con:CFH,Con:NCG}. Since {the introduction of compact quantum metric spaces in the late 1990's \cite{Rie:MSA,Rie:MSS}}, a plethora of interesting examples have been discovered, including matrix-algebras \cite{Rie:MSG}, non-commutative tori \cite{Rie:MSA,Li:DCQ} and certain group $C^*$-algebras \cite{OzawaRieffel2005, ChristRieffel2017}, and in recent years also the non-commutative metric structure of $q$-deformations has begun to unravel \cite{AgKa:PSM, KaadKyed2022, KaadMikkelsen2023, AKK:PolyApprox}. The classical Gromov-Hausdorff distance has moreover been generalised in several interesting ways to the quantum setting  \cite{Rie:GHD, Kerr-Li:GH, Lat:QGH, Lat:GPS}, leading to a number of convergence and continuity results, the seminal one being Rieffel's  theorem that ``matrix algebras converge to the sphere'' \cite{Rie:MSG}.  As for $q$-deformations, their quantum Gromov-Hausdorff continuity {with respect to the deformation parameter $q$} has been verified in two special low-dimensional cases, namely the Podle{\'s} sphere and quantum $SU(2)$ \cite{AKK:Podcon, KaadKyed2022}, and building on the techniques developed in \cite{AKK:Podcon} and \cite{KaadKyed2022}, the present paper undertakes the first systematic study of an entire family of higher dimensional $q$-deformations, namely the quantum projective spaces. \\

More formally, a compact quantum metric space consists of a unital $C^*$-algebra $A$ (or, more generally, an operator system) equipped {with} a seminorm $L\colon A\to [0,\infty]$ with the property that
\[
d_L(\mu,\nu):=\sup\big\{|\mu(a)-\nu(a)| \mid a\in A {\, , \, \,} L(a)\leq 1\big\} 
\]
metrises the weak$^*$-topology on the state space $\C S(A)$, see Section \ref{s:CQMS} for precise definitions.  Non-commutative (differential) geometry, as developed by Connes \cite{Con:NCG}, provides a rich source of interesting examples, in that a spectral triple  $(\C A, H, D)$  gives rise to a natural seminorm by setting
\[
L_D(a):=\|[D,a]\| 
\]
when $a\in \C A$, and extending by infinity to the $C^*$-closure $A$. In many interesting examples, but not always (see e.g.~\cite{KyedNest,PutJul:subshifts, Klisse2026}), this construction gives rise to a compact quantum metric space. The main result in \cite{KaadMikkelsen2023} shows that this is indeed the case when the $C^*$-algebra $C(\CC P_q^\ell)$ of the $\ell$-dimensional quantum projective space is equipped with the spectral triple structure(s) 
discovered by D'Andrea and D\c{a}browski \cite{andrea-dabrowski} (building on \cite{DaSi:DSP} and \cite{AnDaLa2008}), see Section \ref{s:cqms-on-qproj} for details.  In fact,  \cite{KaadMikkelsen2023}  implicitly proves that another, but closely related, seminorm $L_q$ also gives rise to a compact quantum metric space and the aim of the present paper is to provide an in-depth analysis of the seminorm $L_q$, which turns out to be more tractable from the point of view of quantum Gromov-Hausdorff continuity.
%

\begin{theorem}[see Theorem \ref{t:qghcont}]\label{thm:main-cont-result}
The family of {compact} quantum metric spaces {$\big(C(\B CP_q^{\ell}), L_q \big)_{q\in (0,1]}$} varies continuously in $q$ with respect to the  quantum Gromov-Hausdorff distance. 
\end{theorem}

For $q=1$, the $C^*$-algebra  $C(\B CP_1^{\ell})$ agrees with the continuous  function on the classical complex projective space $\B CP^\ell$, which carries a canonical Riemannian structure and thus, in particular, a natural metric $d_{\OO{FS}}$, known as the Fubini-Study metric. From this, $C(\B CP^\ell)$ acquires another natural seminorm defined as 
\[
L_{\OO{FS}}(f)= {\sup\Big\{\frac{|f(x)-f(y)|}{d_{\OO{FS}}(x,y)} \mid x,y\in \B CP^{\ell} \, , \, \, x\neq y\Big\}.}
\]
Our second main result shows that the two seminorms $L_1$ and $L_{\OO{FS}}$ coincide up to a factor $2$.

\begin{theorem}[see Corollary \ref{cor:Lip-norm-identitty-sa} \& \ref{cor:conv-to-classical}]
For $q=1$, it holds that $L_1(f)= \tfrac12 \cdot L_{\OO{FS}}(f)$ for all selfadjoint elements $f\in \C O (\B CP^\ell)$. In particular, the compact quantum metric spaces $\big(C(\B CP_q^{\ell}), L_q\big)$ converge to $\big(C(\B CP^\ell), \tfrac12 \cdot L_{\OO{FS}} \big)$ as $q$ tends to $1$ with respect to the quantum Gromov-Hausdorff distance.
\end{theorem}

The scaling factor $\frac12$ stems from the fact that the Fubini-Study metric $d_{\OO{FS}}$ is scaled to make the natural surjection $S^{2\ell +1} \to \B CP^\ell$ a Riemannian submersion. With this convention, the metric diameter of $\B CP^\ell$ is $\pi/2$, while the seminorm $L_q$ is normalised to ensure that when $\ell=1$ and $q = 1$, one obtains the classical round metric on $S^{2}=\CC P^1$ with metric diameter $\pi$. \\
 
As a byproduct of the techniques developed to show Theorem \ref{thm:main-cont-result}, we also obtain fuzzy approximations of the quantum projective spaces, akin to the fuzzy sphere approximations of the 2-sphere {found by Rieffel in} \cite{Rie:MSG} and generalised to the Podle{\'s} sphere in \cite{AKK:Podcon}.

\begin{cor}[see Lemma \ref{l:qghtoXq} \& \ref{lem:fuzzy-cont}]
For each $q\in (0,1]$ there exists a family of finite dimensional operator systems $(X_q^k)_{k\in \B N_0}$ in $C(\B CP_q^\ell)$ such that $(X_q^k, L_q)_{k\in \B N_0}$ converges to {$\big( C(\B CP_q^\ell), L_q \big)$} with respect to the quantum Gromov-Hausdorff distance.  Moreover, for each $k\in \B N_0$ the family of compact quantum metric spaces $(X_q^k, L_q)_{q\in (0,1]}$ varies continuously in $q$ with respect to the quantum Gromov-Hausdorff distance. 
\end{cor}



To end this introduction, we would like to emphasise that a key aspect of our proof consists of expressing the seminorm $L_q$ in terms of a right action instead of the left action which defines it. More precisely, we find a matrix of elements, referred to as the Dirac element, in the quantised Lie algebra for the quantum unitary group. The interesting phenomenon which we discover is that the left action by the Dirac element describes the seminorm $L_q$ and that the same left action can be conjugated by a unitary into a right action associated with the same Dirac element. This technique already played a key role in our work on the Podle\'s sphere and we show here that the same structure reappears in higher dimensions. The proof of this conjugation result is somewhat ad hoc and we believe that the underlying mechanism governing this conjugation phenomenon still needs to be explored.

\subsubsection*{Statement on AI use} The present paper (i.e.~mathematical contents as well as the text itself) was created entirely by the authors with no involvement from artificial intelligence.
\subsubsection*{Acknowledgements} 
The authors gratefully acknowledge the financial support from  the Independent Research Fund Denmark through grant no.~1026-00371B {and from  the European Commission through the MSCA Staff Exchanges grant no.~101086394.

\section{Quantum groups}
In this section, we recall the definitions and main results concerning the $q$-deformations of the unitary groups and the special unitary groups, as well as the odd-dimensional spheres and the complex projective spaces; for a more elaborate treatment, the reader is referred to the monograph \cite{KlSc:QGR} and the seminal paper \cite{NYM:FRQ}. \\

We fix a natural number $N\geq 1$ and put $\ell := N-1$. The notation $e_1,\ldots,e_N$ refers to the standard orthonormal basis for the finite dimensional Hilbert space $\B C^N$. In this way, we identify the bounded operators on $\B C^N$ with the $N \ti N$ matrices $\B M_N(\B C)$ and the corresponding matrix units are denoted by $e_{ij}$.

\subsection{The $q$-deformed coordinate algebras}\label{ss:coordinate}
Let us fix the deformation parameter $q\in (0,1]$ and consider the universal unital $\B C$-algebra  
$\C O(M_q(N))$ generated by $N^2$ elements $x_{ij}$, $1\leq i,j\leq N$, subject to the following quadratic relations
\begin{equation}\label{eq:quadratic}
\begin{split}
x_{ik}x_{jk}&=q \cd x_{jk}x_{ik} \qquad \qquad \qquad \, \, i<j \\
x_{ki}x_{kj} &=q \cd x_{kj}x_{ki} \qquad \qquad \qquad \, \, i<j \\
[x_{il}, x_{jk}] &=0 \qquad \qquad \qquad \qquad \, \, \, \, i<j \, , \, \, k<l \\
[x_{ik}, x_{jl}] &=(q-q^{-1}) \cd x_{il}x_{jk} \qquad i<j\, , \, \, k<l . 
\end{split}
\end{equation}
%
We obtain from \cite[Section 9.1, Proposition 1]{KlSc:QGR} that $\C O(M_q(N))$ becomes a bialgebra with coproduct and counit determined by the formulae $\De(x_{ij}) := \sum_{k = 1}^N x_{ik} \ot x_{kj}$ and $\epsilon(x_{ij}) := \de_{ij}$.

For any two subsets $I=\{i_1,\dots, i_n\}$ and $J=\{j_1,\dots, j_n\}$ inside $\{1, \dots, N\}$ of the same size and listed in strictly increasing order, the \emph{$(I,J)$-quantum $n$-minor determinant} is defined by
\[
D_{IJ} := \sum_{\si \in S_n} (-q)^{\io(\si)} x_{i_{\si(1)} j_1} \clc x_{i_{\si(n)} j_n} \in  \C O(M_q(N)),
\]
where $S_n$ denotes the group of permutations of the set $\{1,\ldots,n\}$ and $\io(\si)$ is the number of inversions in a permutation $\si \in S_n$. 
For every $i,j \in \{1,\dots, N\}$ the \emph{$(i,j)$-cofactor} is defined as
\[
\wit{x}_{ij} := (-q)^{j - i} D_{  \{i\}^\complement,  \{j\}^\complement } . 
\]
Moreover, for $I = J = \{1,\dots, N\}$, we refer to $D_{IJ}$ as the \emph{quantum determinant} and denote it by $D$. The quantum determinant $D$ belongs to the center of $\C O(M_q(N))$. In fact, for $q \neq 1$, it holds that the center of $\C O(M_q(N))$ is isomorphic to the polynomial ring over $\B C$ in one indeterminate (which is mapped to $D$ under the isomorphism), see \cite[Theorem 1.6]{NYM:FRQ} and \cite{RTF:QLL}. It is also important to record the formula $\De(D) = D \ot D$.

We may view $\C O(M_q(N))$ as a module over the polynomial ring $\B C[t]$ over $\B C$ in a single indeterminate where the module action is given by $x \cd t := x \cd D$. We may also view the unital $\B C$-algebra of Laurent polynomials $\B C[t,t^{-1}]$ as a module over $\B C[t]$ via the inclusion $\B C[t] \su \B C[t,t^{-1}]$. The \emph{coordinate algebra of the quantum general linear group} is the unital complex algebra defined as the balanced tensor product
\[
\C O(GL_q(N)) := \C O(M_q(N)) \ot_{\B C[t]} \B C[t,t^{-1}].
\]
We put $D^{-1} := 1 \ot t^{-1} \in \C O(GL_q(N))$. The coordinate algebra $\C O(GL_q(N))$ can be equipped with an adjoint operation which is determined by the rule
\[
(x_{ij} \ot 1)^* := \wit{x}_{ij} \ot t^{-1} .
\]
It is in this respect relevant to record the formulae
\[
(D \ot 1)^* = (1 \ot t)^* = 1 \ot t^{-1} = D^{-1} . 
\]
We apply the notation $\C O(U_q(N)) := \big( \C O(GL_q(N)), *\big)$ for the corresponding unital $*$-algebra and refer to it as the \emph{coordinate algebra of the quantum unitary group}.

\begin{theorem}[{\cite[Proposition 3.1]{NYM:FRQ}}]
The coordinate algebra  $\C O (U_q(N))$ becomes a  Hopf $*$-algebra by setting
\[
\begin{split}
& \epsilon(x_{ij} \ot 1):= \de_{ij} \, \, , \, \, \, S(x_{ij} \ot 1) := \wit{x}_{ji} \ot t^{-1} \, \, \mbox{ and } \\
& \De(x_{ij} \ot 1) := \sum_{k = 1}^N (x_{ik} \ot 1)\ot (x_{kj} \ot 1) . 
\end{split}
\]
\end{theorem}

It may be shown (see \cite[Proposition 1.1]{NYM:FRQ}) that the matrix $(x_{ij} \ot 1)_{ij}\in \B M_N\big(\C O (U_q(N))\big)$ is unitary, and from the definition of the coproduct $\Delta$ and the counit $\epsilon$ it follows that it is a corepresentation unitary. It can also be verified that $S(D \ot 1) = D^{-1}$.
Remark that in the special case where $N = 1$, we get that $\C O(U_q(1))$ is in fact independent of $q \in (0,1]$ and it agrees with the Hopf $*$-algebra $\C O(S^1) = \B C[z,z^{-1}]$ of Laurent polynomials in the variable $z$ (which we identify with $x_{11} \ot 1 = D \ot 1 = 1 \ot t$).

The \emph{coordinate algebra of the quantum special unitary group} is defined from $\C O(U_q(N))$ by deeming the quantum determinant to be equal to 1:
\[
\C O (SU_q(N)):= \C O(U_q(N))/\inn{D \ot 1 - 1},
\]
so that $\inn{D \ot 1 - 1}$ refers to the two-sided ideal generated by $D \ot 1 - 1 \in \C O(U_q(N))$. In this fashion, $\C O(SU_q(N))$ inherits the structure of a Hopf $*$-algebra from $\C O(U_q(N))$, and the quotient map thereby becomes a homomorphism of Hopf $*$-algebras. We let $u_{ij}$ denote the image of $x_{ij} \ot 1$ under the quotient map and refer to the corepresentation unitary $u := (u_{ij})_{ij} \in \B M_N\big(\C O (SU_q(N))\big)$ as the \emph{fundamental corepresentation} of the quantum special unitary group.
In the situation where $N = 1$, we notice that $\C O(SU_q(1))$ agrees with the trivial Hopf $*$-algebra $\B C$. 

We apply the letter $h$ to denote the Haar state on both of the coordinate algebras $\C O(SU_q(N))$ and $\C O(U_q(N))$ and record that it follows from the general theory of compact quantum group algebras, see e.g. \cite[Section 11.3]{KlSc:QGR}, that $h$ is a $\B C$-valued linear map which satisfies that
\[
h(x^* x) > 0 \, \, \T{ for } \, \, \, x \neq 0 \, \, \T{ and } \, \, \, (h \ot \id) \De(x) = h(x) \cd 1 = (\id \ot h)\De(x) .
\]





\subsection{The quantized enveloping Lie algebras}
In addition to the $q$-deformed coordinate algebras described in Subsection \ref{ss:coordinate}, we will also need the corresponding deformations of the universal enveloping algebras of the relevant Lie algebras. These deformations are named after their inventors and thus referred to as the \emph{Drinfeld-Jimbo algebras} \cite{Jim:DYB,Dri:QG}.

The definition of the quantized enveloping algebra of the Lie algebra of the unitary group here below is due to Jimbo, \cite{Jim:AHY} (except for the $*$-structure). Our exposition follows \cite{NYM:FRQ}.

\begin{dfn} For $q\in (0,1)$, the \emph{quantized enveloping algebra of $\G{u}(N)$} is the universal unital $*$-algebra $\C U_q(\G{u}(N))$ generated by $\ell + 2N$ elements $E_i$, $K_j $ and $K_j^{-1}$, $i \in \{1,\dots, \ell\}$ and $j \in \{1,\ldots,N\}$, subject to the following relations for all $i,m \in \{1,\dots, \ell\}$ and $j,n \in \{1,\ldots,N\}$:
\[
\begin{split}
 & K_n K_j  = K_j K_n \, \, , \, \, \, K_j K_j^{-1} = 1 = K_j^{-1} K_j \, \, \mbox{ and } \, \, \, K_j = K_j^* \\
 & K_j E_i = q^{\de_{ij} - \frac{1}{2} \de_{i-1,j} - \frac{1}{2} \de_{i+1,j}} \cd E_i K_j \\
 & [E_i,E_m^*] = \de_{im} \cd \frac{K_i^2 - K_i^{-2}}{q - q^{-1}} \\
 & E_i^2 E_m - (q + q^{-1}) \cd E_i  E_m E_i +  E_m E_i^2 = 0 \q \, \, \, \, \, \, \, \, \, |i - m | = 1 \\
 & [E_i,E_m] = 0 \qquad \qquad \qquad \qq \qq \q |i-m| > 1 .
 \end{split}
 \]
%
\end{dfn}

For notational convenience, we put $F_i:=E_i^*$.


\begin{theorem}\label{thm:hopf-on-quantum-enveloping}
 The unital $*$-algebra $\C U_q(\G{u}(N))$ becomes a Hopf $*$-algebra with coproduct, counit and antipode determined by the formulae
\begin{align*}
 \De(K_n) &:= K_n \ot K_n &  \De(E_i) &:= E_i \ot K_i + K_i^{-1} \ot E_i \\
 \epsilon(K_n) &:= 1 & \epsilon(E_i) &:= 0 \\ 
 S(K_n) &:= K_i^{-1}  & S(E_i) &:= -q \cd E_i . 
\end{align*}
\end{theorem}
%

For future reference, we record the formulae
\[
S(F_i) = S(E_i^*) = S^{-1}(E_i)^* = - q^{-1} \cd F_i.
\]

%
For $q=1$, the definition of  $\C U_q(\G{u}(N))$ is slightly different. To ensure the best possible alignment with the quantized case, we work with the representation provided by the classical Serre relations for $\G{su}(N)$, see e.g. \cite[Theorem 18.3]{Hum:ILA}. In this respect, note that the Lie algebra $\G{u}(N)$ decomposes as a direct sum $\G{su}(N) \op i \cd \B R$, where $i \cd \B R$ corresponds to the center in $\G{u}(N)$ which is spanned by the skew-hermitian scalar matrices.

\begin{dfn}
The \emph{enveloping algebra of $\G{u}(N)$} is the universal unital $*$-algebra $\C U(\G{u}(N))$ generated by $\ell + N$ elements $E_1,\ldots, E_\ell$ and $H_1,\ldots, H_N$ subject to the following relations, valid for all $i,m \in \{1,\dots, \ell\}$ and $j,n \in \{1,\ldots,N\}$:
\[
\begin{split}
 & [H_n, H_j]  = 0 \, \, \mbox{ and } \, \, \, H_j = H_j^* \\
 & [H_j, E_i] 
 = (2 \de_{ij} - \de_{i-1,j} - \de_{i+1,j}) \cd E_i \\
 & [E_i,E_m^*] = \de_{im} \cd H_i \\
 & \big[ E_i, [E_i, E_m] \big] = 0  \, \, \mbox{ for } \, \, \, |i - m | = 1 \\
 & [E_i,E_m] = 0 \q \, \, \, \, \mbox{ for } \, \, \, |i - m | >  1 .
 \end{split}
\]
\end{dfn}

As above, we put $F_i:=E_i^*$. 

Also $\C U(\G{u}(N))$ admits the structure of a Hopf $*$-algebra where the structure maps are defined as follows:
\begin{align}\label{eq:hopf-def-commutative}
 \De(H_n) &:= H_n \ot 1 +1 \tens H_n &  \De(E_i) &:= E_i \ot 1 + 1 \ot E_i \notag \\
 \epsilon(H_n) &:= 0 & \epsilon(E_i) &:= 0 \\ 
 S(H_n) &:= -H_n  & S(E_i) &:= - E_i . \notag 
\end{align}

\begin{convention}
To homogenise the notation, we define $\C U_1(\G{u}(N)) := \C U(\G{u}(N))$. Moreover, for technical convenience we put $K_j:=1\in \C U(\G{u}(N))$ for $j\in \{1,\dots, N\}$. This has the effect that many formulae appearing below may be defined in a single closed form valid for all $q\in (0,1]$.
\end{convention}

For $q \in (0,1]$ we let $\C U_q(\G{su}(N))$ denote the \emph{quantized enveloping algebra of $\G{su}(N)$}. This is a Hopf $*$-algebra which is defined exactly as the Hopf $*$-algebra $\C U_q(\G{u}(N))$ except that the generators $K_N$ and $K_N^{-1}$ are omitted for $q \in (0,1)$ and similarly, for $q = 1$, the generator $H_N$ has to be removed from the definition. In particular, we have a homomorphism of Hopf $*$-algebras $\io \colon \C U_q(\G{su}(N)) \to \C U_q(\G{u}(N))$ which sends generators to generators in the obvious way. Notice that for $N = 1$ we get that $\C U_q(\G{su}(1))$ agrees with the trivial Hopf $*$-algebra $\B C$.

\subsection{The pairings}
The Hopf $*$-algebras associated to the quantum unitary group are related by means of a dual pairing, see e.g. \cite[Section 1.2.7]{KlSc:QGR}. A similar dual pairing also exists for the Hopf $*$-algebras associated to the quantum special unitary group. We are now going to review both of these pairings.

Let us fix the deformation parameter $q \in (0,1]$ and note that $\C U_q( \G{u}(N))$ admits a
unital $*$-homomorphism $\pi \colon \C U_q( \G{u}(N)) \to \B B(\B C^N)$, defined on generators by the formulae
\[
\begin{split}
\pi(E_i) & := e_{i+1,i} \, \, \T{ and } \, \, \, \pi(K_n) := \sum_{j = 1}^N e_{jj} \cd q^{\frac{1}{2} ( \de_{j,n+1} - \de_{j,n})} \q \T{for } q\in (0,1) \\
\pi(E_i) &:= e_{i+1,i} \, \, \T{ and } \, \, \, \pi(H_n) := \sum_{j = 1}^N (\de_{j,n+1} - \de_{j,n}) \cd e_{jj} \q \T{for } q=1.
\end{split}
\]
For every $i,j \in \{1,\ldots,N\}$, the notation $\pi_{ij} \colon \C U_q(\G{u}(N)) \to \B C$ refers to the functional given by $\pi_{ij}(\eta) := \inn{e_i,\pi(\eta) e_j}$.


The dual pairings we are interested in can then be defined in terms of the family of functionals $\pi_{ij} \colon \C U_q(\G{u}(N)) \to \cc$ and the associated functionals $\pi_{ij} \circ \io \colon \C U_q(\G{su}(N)) \to \B C$. The relevant result is stated here below and we refer the reader to \cite[Section 9.4, Theorem 18]{KlSc:QGR}, \cite[Proposition 1.3]{NYM:FRQ}, and \cite[Theorem 2.7]{KaadMikkelsen2023} for a proof. 

%
%
%
%
\begin{theorem}\label{t:dualpair}
 There exists a unique dual pairing of Hopf $*$-algebras $\inn{-,-} \colon \C U_q(\G{u}(N)) \ti \C O( U_q(N)) \to \B C$ such that
 \begin{equation}\label{eq:pairuN}
   \inn{\eta,x_{ij} \ot 1} = \pi_{ij}(\eta) \q \mbox{for all } i,j\in \{1,\dots, N\} . 
 \end{equation}
 Moreover, this dual pairing descends to a unique dual pairing of Hopf $*$-algebras $\inn{-,-} \colon \C U_q(\G{su}(N)) \ti \C O(SU_q(N))$ such that
\begin{equation}\label{eq:pairsuN}
\inn{\eta,u_{ij}} = \inn{\io(\eta),x_{ij} \ot 1} = \pi_{ij}(\io(\eta)) 
\q \mbox{for all } i,j \in \{1,\ldots,N\}.
\end{equation}
\end{theorem}


We now review two actions associated with the above pairings at the level of the quantum special unitary group but notice that the results here below also have analogues for the quantum unitary group. We are only stating the results for the quantum special unitary group since these versions are best in line with our primary concerns.

For $\eta\in \C U_q(\G{su}(N))$ we define two linear maps $\pa_\eta, \delta_\eta \colon \C O(SU_q(N))\to \C O(SU_q(N))$ by
\[
\pa_\eta(x):=(\inn{S^{-1}(\eta),  - } \otimes \id )\Delta(x) \, \, \T{ and } \, \, \, \delta_\eta(x):=(\id \otimes \inn{S^{-1}(\eta),  - }  )\Delta(x).
\]
This defines a left action $\partial$ and a right action $\delta$ of $\C U_q(\G{su}(N))$ on the vector space $\C O(SU_q(N))$. Remark that the inverse antipodes in the formulae for the above actions are inserted in order to conform with the approach to the spectral geometry of quantum projective spaces developed in \cite{andrea-dabrowski}. In particular, the notation here differs from the corresponding notation in \cite{AKK:Podcon} and \cite{KaadKyed2022}.

In the next lemma we apply sumless Sweedler notation for the coproducts appearing. The proof is a standard exercise in properties of dual pairings of Hopf $*$-algebras.

\begin{lemma}\label{lem:general-formulas-for-left-and-right}
For all $\eta\in \C U_q(\G{su}(N))$ and $x,y\in \C O(SU_q(N))$ we have that
\begin{align*}
\delta_{\eta}(x^*)&=\delta_{S(\eta^*)}(x)^* & \pa_{\eta}(x^*)&=\pa_{S(\eta^*)}(x)^*  \\
\pa_\eta(xy) &= \pa_{\eta_{(2)}}(x)\pa_{\eta_{(1)}}(y)  & \delta_\eta(xy) &= \delta_{\eta_{(2)}}(x)\delta_{\eta_{(1)}}(y) .
\end{align*}
\end{lemma}
%

We will be working extensively with both of the actions $\pa$ and $\de$, and therefore gather a number of relevant formulae in the two lemmas below. 
The first of these lemmas describe the algebraic properties of the endomorphism $\pa_\eta \colon \C O(SU_q(N)) \to \C O(SU_q(N))$ in the case where $\eta$ is one of the generators. It can be proved by consulting Lemma \ref{lem:general-formulas-for-left-and-right} and the defining properties of the Hopf $*$-algebra $\C U_q(\G{su}(N))$. The same result holds verbatim with $\delta$ instead of $\partial$.

\begin{lemma}\label{l:leibnizI}
For all $x,y \in \C O (SU_q(N))$ it holds that
\[
\begin{split}
\pa_{E_i}(xy) & = \pa_{E_i}(x)\pa_{K_i^{-1}}(y) + \pa_{K_i}(x)\pa_{E_i}(y)
\, \, \mbox{ and } \ \, \, \, \pa_{E_i}(x^*) = -q^{-1} \cd \pa_{F_i}(x)^* \\
\pa_{F_i}(xy) & = \pa_{F_i}(x)\pa_{K_i^{-1}}(y) + \pa_{K_i}(x)\pa_{F_i}(y)
\, \, \mbox{ and } \ \, \, \, \, \pa_{F_i}(x^*)  = -q \cd \pa_{E_i}(x)^* \\
\pa_{K_i}(xy) & = \pa_{K_i}(x)\pa_{K_i}(y) 
\q \q \q \, \, \, \, \, \, \, \, \mbox{ and } \ \, \, \, \pa_{K_i}(x^*) = \pa_{K_i^{-1}}(x)^* .
\end{split}
\]
Moreover, for $q = 1$ we have that
\[
\pa_{H_i}(xy) = \pa_{H_i}(x) \cd y + x \cd \pa_{H_i}(y) \, \, \mbox{ and } \, \, \,
\pa_{H_i}(x^*) = - \pa_{H_i}(x)^* .
\]
\end{lemma}


In the next lemma we describe the values of our actions on the entries of the fundamental corepresentation $u$, and to increase readability, we only list the non-trivial values. The proof follows by applying the explicit formula for the pairing in Theorem \ref{t:dualpair}. 
%

\begin{lemma}\label{l:deltaaction}
For all $r\in \{1,\dots, \ell\} $ and $i,j\in \{1,\dots, N\}$ the following formulae are valid:
\begin{align*}
\delta_{E_r}(u_{ir})&=-q^{-1}\cd u_{i,r+1} &   \pa_{E_r}(u_{r+1,j}) & =  -q^{-1} \cd u_{rj} \\
\delta_{F_r}(u_{i,r+1})&= -q \cd u_{ir} &  \pa_{F_r}(u_{ri}) &=  - q \cd u_{r+1,j}\\
\delta_{K_r}(u_{ij})&=q^{\frac{1}{2}(\delta_{jr}-\delta_{j,r+1})}\cdot u_{ij} & \pa_{K_r}(u_{ij})&  = q^{\frac{1}{2}(\de_{ir} -  \de_{i,r+1})} \cd u_{ij} .
\end{align*}
Moreover, for $q = 1$ we have that
\begin{align*}
  \de_{H_r}(u_{ir}) & = u_{ir} & \pa_{H_r}(u_{rj}) & = u_{rj} \\
  \de_{H_r}(u_{i,r+1}) & = - u_{i,r+1} & \pa_{H_r}(u_{r+1,j}) & = -u_{r+1,j} .
\end{align*}
\end{lemma}

\subsection{The $C^*$-algebraic picture}\label{ss:Cstarpicture}
Let us start out by fixing the deformation parameter $q \in (0,1]$. Since the fundamental corepresentation $u \in \B M_N\big( \C O(SU_q(N))\big)$ is unitary, it follows that $\C O(SU_q(N))$ admits a universal $C^*$-completion which we denote by $C(SU_q(N))$. The comultiplication extends to a unital $*$-homomorphism $\Delta \colon C(SU_q(N))\to C(SU_q(N))\ot_{\T{min}} C(SU_q(N))$ into the minimal tensor product, which provides $C(SU_q(N))$ with the structure of a $C^*$-algebraic compact quantum group in the sense of Woronowicz \cite{Wor:CMP, wor:cpqgrps}.   We assume familiarity with the basics of the theory of $C^*$-algebraic compact quantum groups and refer the reader to the monographs \cite{KlSc:QGR, Timmermann-book, NeTu:CQGR} for background on these.  Note that, by universality of the $C^*$-completion, it also follows by construction that the counit extends to a unital $*$-homomorphism $\epsilon \colon C(SU_q(N))\to \B C$. 
  
  By the main result of \cite{Nagy1993}, we know that the Haar state on $\C O(SU_q(N))$ extends to a \emph{faithful} state on $C(SU_q(N))$ which we still denote by $h \colon C(SU_q(N)) \to \B C$. Hence denoting the GNS Hilbert space associated with the Haar state by $L^2(SU_q(N))$, we obtain that the GNS-representation $C(SU_q(N)) \to \B B\big(L^2(SU_q(N))\big)$ is also faithful.

In the special case where $q = 1$ it follows by a Gelfand duality argument that $C(SU_1(N))$ is $*$-isomorphic to the commutative unital $C^*$-algebra $C(SU(N))$ of continuous $\B C$-valued functions on the special unitary group. In this fashion, the matrix entry $u_{ij} \in \C O(SU_1(N))$ corresponds to the coordinate projection $\te_{ij} : M \mapsto \inn{e_i, M e_j}$. Accordingly, we identify $\C O(SU_1(N))$ with the unital $*$-algebra $\C O(SU(N))$ of regular functions on $SU(N)$ which is the smallest unital $*$-subalgebra of $C(SU(N))$ containing the coordinate projections $\te_{ij}$. 
  
  Let us finish this subsection by letting the deformation parameter $q$ vary and review the continuous field of $C^*$-algebras (see e.g. \cite{Bla:DCH} for background on this theory) that quantum $SU(N)$ fits into. For fixed $\delta>0$, the family of unital $C^*$-algebras $\big(C(SU_q(N))\big)_{q\in [\delta, 1]}$ are fibres in a continuous field of $C^*$-algebras $C(SU_\bullet(N))$, and there exists a unitary $u_\bullet \in \B M_N(C(SU_\bullet(N)))$ whose fibre at each $q\in [\delta, 1]$ agrees with the fundamental corepresentation $u_q$ of $SU_q(N)$.  In the case $N=2$, this was proven by Blanchard \cite[Th\'eor\`eme 3.3 \& Proposition 7.1]{Bla:DCH} and for $N\geq 2$ by Nagy \cite[Theorem 3.4]{Nagy1998DeformationKTheory}. We emphasise that the continuity property of the field means that for every element $x_\bullet \in C(SU_\bullet(N))$, we obtain a continuous map $q \mapsto \| x_q \|$ from $[\de,1]$ to $[0,\infty)$. Notice here that for every $q \in [\de,1]$, the notation $x_q \in C(SU_q(N))$ refers to the value of $x_\bullet$ under the quotient map $\pi_q \colon C(SU_\bullet(N)) \to C(SU_q(N))$.






\subsection{Quantum spheres and quantum projective spaces}\label{sec:quantum-spheres-and-proj-spaces}
In this subsection we introduce the odd-dimensional quantum spheres and the associated quantum projective spaces \cite{VaksmanSoibelman1990}, the latter of which is the main object of study in the present paper.

We assume that $N \geq 2$ and fix the deformation parameter $q \in (0,1]$. For notational convenience, we put 
\[
w_i := x_{Ni} \ot 1 \in \C O(U_q(N)) \, \, \T{ and } \, \, \, z_i:= u_{Ni} \in \C O(SU_q(N)) \q \T{for all } i\in \{1,\dots, N\}.
\]
Recall that $\ell = N-1$.

\begin{dfn}
The \emph{coordinate algebra of the $(2\ell+1)$-dimensional quantum sphere}, $\C O(S_q^{2\ell +1})$,  is defined as the unital $*$-subalgebra of $\C O(SU_q(N))$ generated by the elements $z_1,\ldots, z_N$. The norm-closure of $\C O(S_q^{2\ell + 1})$ inside $C(SU_q(N))$ is denoted by $C(S_q^{2\ell + 1})$.
\end{dfn}

The next proposition identifies the $C^*$-algebraic quantum sphere $C(S_q^{2\ell + 1})$ with an explicit universal unital $C^*$-algebra. A detailed proof in the case where $q \in (0,1)$ can be found in \cite[Section 2.5]{MikkelsenKaad2023-Haar}, see also the papers \cite{HongSzymanski2002} and \cite{And:QSG}. For completeness we present a separate argument here below in the case where $q = 1$.

\begin{proposition}\label{p:identifyquantumsphere}
It holds that $C(S_q^{2\ell + 1})$ agrees with the universal unital $C^*$-algebra with generators $z_1,\ldots,z_N$ subject to the relations:
\begin{equation}\label{eq:sphererel}
\begin{split}
z_iz_j &=q \cd z_j z_i \, \, \, \, \, \,  \mbox{for } i < j \qq \mbox{ and } \, \, \, 
z_i^* z_j =q \cd z_jz_i^* \, \, \, \, \, \, \mbox{for } i \neq j \\
z_i^*z_i&= z_iz_i^* + (1-q^2) \cd \sum_{j = 1}^{i - 1} z_jz_j^* \, \, \, \,  \, \, \, \mbox{ and } \, \, \, \q
 \sum_{i = 1}^N z_iz_i^* =1 .
\end{split}
\end{equation}
\end{proposition}
\begin{proof}
Suppose that $q = 1$. Let $C(S^{2\ell + 1})$ denote the commutative unital $C^*$-algebra of continuous functions on the $(2\ell + 1)$-dimensional sphere $S^{2\ell + 1}$. A Gelfand duality argument shows that $C(S^{2\ell + 1})$ agrees with the universal commutative unital $C^*$-algebra with generators $\ze_1,\ldots,\ze_N$ which, a part from commutativity between themselves and their adjoints, are subject to the single relation $\sum_{i = 1}^N \ze_i \ze_i^* = 1$. In this fashion, $\ze_i$ corresponds to the $i^{\T{th}}$ coordinate projection upon viewing $S^{2\ell + 1}$ as a subset of $\B C^N$. We now observe that $S^{2\ell + 1}$ is homeomorphic to the quotient space $SU(\ell) \backslash SU(N)$ where $SU(\ell)$ acts from the left on $SU(N)$ via the inclusion $M \mapsto M \op 1$. At the level of continuous functions, we thereby obtain that $C(S^{2\ell + 1})$ is $*$-isomorphic to the unital $C^*$-subalgebra of $C(SU(N))$ which is generated by the coordinate projections $\te_{Ni}$ for $i \in \{1,\ldots,N\}$ and the corresponding isomorphism sends $\ze_i$ to $\te_{Ni}$. The result now follows by applying the identification of $C(SU_1(N))$ with $C(SU(N))$ described in Subsection \ref{ss:Cstarpicture}. Indeed, we get that $C(S^{2\ell + 1})$ is $*$-isomorphic to $C(S_1^{2\ell + 1})$ via the $*$-isomorphism that sends $\ze_i$ to $z_i$.
\end{proof}

We apply the notation from the proof of Proposition \ref{p:identifyquantumsphere} and define the unital $*$-subalgebra $\C O(S^{2\ell + 1})$ of regular functions on $S^{2\ell + 1}$ as the smallest unital $*$-subalgebra of $C(S^{2\ell + 1})$ containing the generators $\ze_1,\ldots, \ze_N$. We are tacitly identifying $C(S^{2\ell + 1})$ with $C(S^{2\ell + 1}_1)$ and accordingly we also identify $\C O(S^{2\ell + 1})$ with $\C O(S^{2\ell + 1}_1)$. These identifications map $\ze_i$ to $z_i$.

Returning to the general case with no conditions on $q \in (0,1]$, we record the following result:

\begin{proposition}\label{p:sphereinU}
The coordinate algebra $\C O(S^{2\ell + 1}_q)$ is $*$-isomorphic to the smallest unital $*$-subalgebra of $\C O(U_q(N))$ which contains the elements $w_1,\ldots,w_N$ via the isomorphism which sends $z_j$ to $w_j$. In particular, we obtain that the right action $\de$ of $\C U_q(\G{u}(N))$ on $\C O(U_q(N))$ induces a right action $\de$ of $\C U_q(\G{u}(N))$ on $\C O(S^{2\ell + 1}_q)$.
\end{proposition}
\begin{proof}
The result regarding the $*$-isomorphism sending $z_j$ to $w_j$ follows immediately from Proposition \ref{p:identifyquantumsphere} and \cite[Proposition 4.4]{NYM:FRQ}. Remark in this respect that the quotient map from $\C O(U_q(N))$ to $\C O(SU_q(N))$ sends $w_j$ to $z_j$. The fact that the right action $\de$ preserves the unital $*$-subalgebra generated by the elements $w_1,\ldots,w_N \in \C O(U_q(N))$ follows by noting that the coproduct $\De$ on $\C O(U_q(N))$ satisfies that $\De(w_j) = \sum_{k = 1}^N w_k \ot (x_{kj} \ot 1)$ for all $j \in \{1,\ldots,N\}$.
\end{proof}

\begin{dfn}
The \emph{coordinate algebra of the $\ell$-dimensional quantum projective space}, $\C O(\B CP_q^\ell)$, is defined as the unital $*$-subalgebra of $\C O(S_q^{2\ell +1})$ generated by the elements $z_iz_j^{*}$ for $i,j\in \{1,\dots, N\}$. The norm-closure of $\C O(\B CP_q^\ell)$ inside $C(S_q^{2\ell + 1})$ is denoted by $C(\B CP_q^\ell)$.
\end{dfn}

It follows from Proposition \ref{p:identifyquantumsphere} that the $C^*$-algebraic quantum sphere $C(S_q^{2\ell + 1})$ carries a strongly continuous circle action given by $z_i \mapsto \la \cd z_i$ for all $i \in \{1,\ldots,N\}$ and all $\la \in S^1$. This circle action induces a circle action on the coordinate algebra $\C O(S_q^{2\ell + 1})$ and it can be verified by using the relations in \eqref{eq:sphererel} that $\C O(\B CP_q^\ell)$ agrees with the corresponding fixed point algebra. Accordingly, we also obtain that $C(\B CP_q^\ell)$ agrees with the fixed point algebra for the circle action on $C(S_q^{2\ell + 1})$.

In line with the above considerations, we think of $\B CP^\ell$ as the quotient space $S^{2\ell + 1}/S^1$, where the circle $S^1$ acts on the odd-dimensional sphere $S^{2\ell + 1} \su \B C^N$ via the assignment
  \begin{equation}\label{eq:circleactionsphere}
\mu \cd (\xi_1,\ldots,\xi_N) := ( \mu \xi_1,\ldots, \mu \xi_N) \q \mu \in S^1 \, , \, \, (\xi_1,\ldots,\xi_N) \in S^{2\ell + 1}.
\end{equation}
In this fashion, the commutative unital $C^*$-algebra $C(\B CP^\ell)$ of continuous functions on $\B CP^\ell$ is identified with a unital $C^*$-subalgebra of $C(S^{2\ell + 1})$ and the argumentation already presented in this subsection entails that this unital $C^*$-subalgebra agrees with $C(\B CP_1^\ell)$. The notation $\C O(\B CP^\ell) \su C(\B CP^\ell)$ refers to the regular functions on $\B CP^\ell$ given by the smallest unital $*$-subalgebra containing the functions $\ze_i \ze_j^*$ (for $i,j \in \{1,\ldots,N\}$). We are tacitly identifying $\C O(\B CP^\ell)$ with $\C O(\B CP_1^\ell)$ (identifying $\ze_i \ze_j^*$ with $z_i z_j^*$).
%

Let us end this section by describing an explicit vector space basis for the coordinate algebras of the quantum spheres and the quantum projective spaces. The result appears to be well known, but we have not been able to find a proof in the literature. Notice in this respect that the statement in \cite[Section 11.6.4, Proposition 64]{KlSc:QGR} regarding vector space bases is incorrect.

For $I,J \in \B N_0^\ell$ and $k \in \B Z$, we introduce the notation
  \begin{equation}\label{eq:defbasismono}
\om(I,J,k) := z_N^{i_1}(z_N^*)^{j_1} \clc z_2^{i_\ell} (z_2^*)^{j_\ell} z_1^k,
  \end{equation}
applying the convention that $z_1^k = (z_1^*)^{-k}$ for $k \in \B Z$ with $k < 0$.
  
\begin{proposition}\label{p:basismono}
  The elements of the set
  \begin{equation}\label{eq:basismono}
\big\{ \om(I,J,k)  \mid I,J \in \B N_0^\ell \, , \, \, k \in \B Z \big\}  
\end{equation}
form a vector space basis for $\C O(S_q^{2\ell + 1})$,  Moreover, the elements of the set
\[
\big\{ \om(I,J,k) \mid I,J \in \B N_0^\ell \, , \, \, k \in \B Z \, \, , \, \, \, k + |I| = |J| \big\}   
\]
form a vector space basis for $\C O(\B CP_q^\ell)$.
\end{proposition}
\begin{proof}
  We focus on showing that the elements of the set in \eqref{eq:basismono} are linearly independent leaving the rest of the claims to the diligent reader. The argument splits into two cases according to whether $q \in (0,1)$ or $q = 1$.
  
  Suppose first that $q \in (0,1)$. In this case we apply a well-known unital $*$-homomorphism $\pi_N \colon C(S_q^{2\ell + 1}) \to {\B B\big( \ell^2(\B N_0)^{\ot \ell} \ot \ell^2(\B Z) \big)}$ which can for instance be found in \cite[Proposition 2.9]{MikkelsenKaad2023-Haar}. To describe this unital $*$-homomorphism explicitly, we introduce the bounded operators $W , D \in \B B\big( \ell^2(\B N_0) \big)$ and $U \in \B B\big(\ell^2(\B Z) \big)$ by
  \[
 \begin{split}
 W(e_n) & := \sqrt{1 - q^{2(n+1)}} \cd e_{n+1} \, \, , \, \, \, 
 D(e_n) := q^n \cd e_n \, \, \, \T{for } n \in \B N_0 \, \, \, \T{and } \\
  U(e_k) &:= e_{k+1} \, \, \, \T{for } k \in \B Z .
 \end{split}
 \]
It then holds that
\[
\pi_N(z_m) = \fork{ccc}{D^{\ot \ell} \ot U & \T{for} & m = 1 \\ D^{\ot (N-m)} \ot W \ot \id^{\ot (m-2)} \ot \id & \T{for} & m > 1} .
\]
Using this unital $*$-homomorphism it suffices to show that the elements of the set
\[
\big\{ \pi_N\big( \om(I,J,k)\big) \mid I,J \in \B N_0^\ell \, , \, \, k \in \B Z \big\}
\su \B B\big( \ell^2(\B N_0)^{\ot \ell} \ot \ell^2(\B Z) \big)
\]
are linearly independent. Suppose thus that 
\[
x = \sum_{I,J \in \B N_0^\ell \, , \, \, k \in \B Z} \al_{I,J,k} \cd \pi_N\big(\om(I,J,k)\big) = 0 ,
\]
where at most finitely many of the coefficients $\al_{I,J,k} \in \B C$ are different from zero. To ease the notation, put $e_I := e_{i_1} \olo e_{i_\ell}$ for $I = (i_1,\ldots,i_\ell) \in \B N_0^\ell$ and ${\bf 0} := (0,\ldots,0) \in \B N_0^\ell$.

Let us first show that $\al_{I,{\bf 0},k} = 0$ for all $I \in \B N_0^\ell$ and all $k \in \B Z$. Indeed, let $I \in \B N_0^\ell$ and $k \in \B Z$ be given and observe that
\[
0 = \binn{e_I \ot e_k, x \cd (e_{\bf 0} \ot e_0) } = \al_{I,{\bf 0},k} \cd \binn{e_I \ot e_k, \pi_N\big(\om(I,{\bf 0},k)\big) \cd (e_{\bf 0} \ot e_0) } 
\]
where the inner product on the right hand side is non-zero. This entails that $\al_{I,{\bf 0},k} = 0$. We proceed by induction on $|J|$, the base case $|J|=0$ just being covered. Assume therefore that $\alpha_{I,J,k}=0$ for all $I,k$ and $J$ with $|J|<n$  for some fixed $n\in \B N$, and consider an index $J^0=(j^0_1,\dots, j_\ell^0)$ with $|J^0|=n$. For any other index  $J=(j_1,\dots, j_\ell)$, if there exists $i\in \{1, \dots, \ell\}$ with $j_i>j_{i}^0$  then for any $I \in \B N_0^\ell$ and $k \in \B Z$ we have
\[
\pi_N\big(\om(I,J,k)\big) (e_{J^0} \ot e_0)=0.
\]
On the other hand, any $J$ with $J\neq J_0$ and $j_i\leq j_{i}^0$ for all $i\in \{1,\dots, \ell\}$ is covered by the induction hypothesis, and from this we infer that for any  $I \in \B N_0^\ell$ and $k \in \B Z$, we have 
\[
0 = \binn{e_I \ot e_k, x \cd (e_{J^0} \ot e_0) }
= \al_{I,J^0,k} \cd \binn{e_I \ot e_k, \pi_N\big(\om(I,J^0,k)\big) \cd (e_{J^0} \ot e_0) },
\]
where the inner product on the right hand side is non-zero. This entails that $\al_{I,J^0,k} = 0$ for all $I \in \B N_0^\ell$ and all $k \in \B Z$. This ends the proof of the proposition for $q\in (0,1)$.

Suppose next that $q = 1$. Let us define the standard $\ell$-simplex
\[
\De^\ell := \big\{ (t_1,\ldots,t_N) \in [0,1]^N \mid \sum_{j = 1}^N t_j = 1 \big\}
\]
and denote the coordinate projections by $\tau_1,\ldots,\tau_N \colon \De^\ell \to [0,1]$. We apply the notation $C(\De^\ell)$ for the commutative unital $C^*$-algebra of continuous functions on $\De^\ell$ and we let $\C O(\De^\ell) \su C(\De^\ell)$ denote the regular functions on $\De^\ell$ defined as the smallest unital $*$-subalgebra containing $\tau_i$ for all $i \in \{1,\ldots,N\}$. We record that the elements of the set
\[
\big\{ \tau_1^{n_1} \clc \tau_\ell^{n_\ell} \mid n_1,\dots, n_\ell \in \B N_0 \big\}
\]
form a vector space basis for $\C O(\De^\ell)$.

Let us also consider the action of the $N$-torus $\B T^N$ on $C(S^{2\ell + 1})$ given by $\mu \cd \ze_i := \mu_i \ze_i$ for all $\mu = (\mu_1,\ldots,\mu_N) \in \B T^N$ and all $i \in \{1,\ldots,N\}$. This action preserves the unital $*$-subalgebra of regular functions $\C O(S^{2\ell + 1})$ and the corresponding fixed point algebra can be identified with $\C O(\De^\ell)$ via the $*$-isomorphism which identifies $\tau_i$ with $\ze_i \ze_i^*$.

In general, the spectral subspaces associated to the action of $\B T^N$ on $\C O(S^{2\ell + 1})$ are linearly independent and labelled by elements in the abelian group $\B Z^N$. Moreover, for $m = (m_1,\ldots,m_N) \in \B Z^N$ it holds that the corresponding spectral subspace is given by
\[
\begin{split}
  \C O(S^{2\ell + 1})_m & := \big\{ x \in \C O(S^{2\ell + 1}) \mid \mu \cd x = \mu_1^{m_1} \clc \mu_N^{m_N} \cd x \T{ for all } \mu \in \B T^N \big\} \\
  & = \T{span}_{\B C} \big\{ \om(I,J,k) \mid m_N = k \, \, , \, \, \, i_s - j_s = m_s \, \, \T{ for all } s \in \{1,\ldots,\ell\} \big\} \\
  & = \C O(\De^\ell) \cd \ze_1^{m_1} \clc \ze_N^{m_N},
\end{split}
\]
where we apply the convention that $\ze_s^{m_s} := (\ze_s^*)^{-m_s}$ in case $m_s < 0$. The result of the proposition for $q = 1$ now follows by observing that multiplication by the coordinate projection $\tau_s$ induces an injective map on $\C O(\De^\ell)$ for all $s \in \{1,\ldots,N\}$.
%
\end{proof}

\section{Compact quantum metric spaces}\label{s:CQMS}
The aim of the present section is to provide a brief introduction to Rieffel's theory of compact quantum metric spaces \cite{Rie:MSS,Rie:MSA,Rie:GHD}. We are here focusing on the approach based on operator systems, see \cite{Ker:MQG, Kerr-Li:GH}, but note that alternative approaches based on $C^*$-algebras \cite{Li:ECQ,Lat:QGH} are also available. We remark that the original papers of Rieffel are primarily written in the context of order unit spaces.

\begin{dfn}
A (concrete) operator system $X$ is a linear subspace of a unital $C^*$-algebra which is closed under the involution and contains the unit. 
\end{dfn}

Note that we do not demand that an operator system be closed and that the ambient $C^*$-algebra is part of the defining data; for an  intrinsic characterisation, see \cite{ChEf:IOS,Wer:SLI}. An element in an operator system $X$ is said to be positive if this is the case in the ambient $C^*$-algebra and the state-space $\C S(X)$ is defined as
\[
\C S(X):=\{\mu\colon X \to \CC \mid \mu \text{ linear, positive and unital}\}
\]
A standard argument shows that states are automatically bounded for the $C^*$-norm and the restriction map defines a weak$^*$-homeomorphism between the state space of $X$ and the state space of its norm-closure $\overline{X}$. In what follows, we will therefore often tacitly identify the two state spaces. 

\begin{dfn}[{\cite{Rie:matricial-bridges}}]\label{def:slip}
A \emph{slip-norm} on an operator system $X$ is a seminorm $L\colon X \to [0,\infty)$ such that $L(1)=0$ and $L(x^*)=L(x)$  for all $x\in X$. 
\end{dfn}

From a slip-norm $L$ on an operator system $X$ one obtains the {\emph{Monge-Kantorovich metric} on the state space $\C S(X)$ by setting} 
\[
d_L(\mu,\nu):=\sup\big\{{|\mu(x)-\nu(x)| \mid x\in X \, , \, \, L(x)\leq 1}\big\}.
\]
Remark that $d_L$ is in fact an extended metric in so far that the distance between two states can be equal to infinity.

\begin{dfn}\label{def:cqms}
A slip-norm $L \colon X \to [0,\infty)$ is called a \emph{Lip-norm}, if $d_L$ metrises the weak$^*$-topology on $\C S(X)$ and in this case the pair $(X,L)$ is called a \emph{compact quantum metric space}.
\end{dfn}

\begin{remark}\label{rem:closure-as-cqms}
As is standard, we will often extend  $L$ to the closure $\overline{X}$ of $X$ by defining it to be infinite on $\overline{X}\setminus X$ and not make any notational distinction between $L$ and its extension to $\overline{X}$. In the same vein, we will also refer to $(\overline{X},L)$ as a compact quantum metric space, if $L$ is a Lip-norm on $X$.
\end{remark}


\begin{example}\label{ex:commutative}
The definition of a compact quantum metric space is modelled upon the following commutative example: If $(M,d)$ is a compact metric space, then
\[
\Lip(M):=\big\{f\in C(M) \mid f \text{ is Lipschitz continuous}\big\}
\]
is a dense operator system in $C(M)$ and setting
\[
L_d(f) = \sup\Big\{\frac{|f(x)-f(y)|}{d(x,y)}\mid x,y\in M, x\neq y\Big\}
\]
defines a Lip-norm on $\Lip(M)$. This dates back to \cite{KaRu:FSE, KaRu:OSC}; for a more modern approach, see \cite{Kaad2023}. 
\end{example}

Verifying  that a given slip-norm is indeed a Lip-norm directly at the level of state spaces is a non-trivial task, but the problem can be transferred to the {operator system} level as the following result {shows:}

\begin{theorem}[\cite{Rie:MSA}]\label{thm:rieffels-criterion}
The pair $(X,L)$ is a compact quantum metric space if and only if the image of the set  $\{x\in X \mid L(x)\leq 1\}$  under the quotient map $X \to X/\B C$ is totally bounded.
\end{theorem}

For an alternative criterion, see \cite[Theorem 3.1]{Kaad2023}.

\subsection{Spectral metric spaces}\label{sec:sms}
We now turn to some of the most important examples of compact quantum metric spaces, namely those arising from non-commutative differential {geometry, \cite{Con:CFH,Con:NCG}}.

Let $D \colon \Dom(D) \to H$ be a selfadjoint unbounded operator. We say that a bounded operator $T \colon H \to H$ is a \emph{Lipschitz operator} with respect to $D$, if $T$ preserves $\Dom(D)$ and the commutator $[D,T] \colon \Dom(D) \to H$ extends to a bounded operator on $H$. The subset of Lipschitz operators $\Lip_D(H) \su \B B(H)$ then forms a unital $*$-subalgebra which is equipped with a closed derivation
\[
\partial_D\colon \Lip_D(H) \to \B B(H) \q \partial_D(T):=\overline{[D,T]} 
\]
satisfying that $\partial_D(T^*) = - \partial_D(T)^*$. We refer to $\Lip_D(H)$ as the \emph{Lipschitz algebra}.\\
Let now $\C A \su \Lip_D(H)$ be a unital $*$-subalgebra and denote the norm-closure of $\C A$ inside $\B B(H)$ by $A$. We define the norm-dense unital $*$-subalgebra
\[
\Lip_D(A) := A \cap \Lip_D(H) 
\]
of $A$ together with the slip-norm $L_D^{\max} \colon \Lip_D(A) \to [0,\infty)$ given by 
\[
L_D^{\max}(a):= \|\partial_D(a)\| .
\]
Restricting the slip-norm $L_D^{\max}$ to the unital $*$-subalgebra $\C A \subseteq \Lip_D(A)$ we obtain another slip-norm, which we will denote by $L_D \colon \C A \to [0,\infty)$.

\begin{dfn}[{\cite{BMR:DSS}}]
If $(\C A, H, D)$ is a unital spectral triple and $L_D$ is a Lip-norm then $(\C A, H, D)$ is called a \emph{spectral metric space}.
\end{dfn}

This construction gives rise to a large number of interesting examples of compact quantum metric spaces (see for instance \cite{Li:DCQ, OzawaRieffel2005, Christensen-Ivan:spectral-triples, ChristRieffel2017, AgKa:PSM}), but it should be noted that neither $L_D^{\max}$ nor $L_D$ is a Lip-norm in general (see \cite{PutJul:subshifts, KyedNest, Klisse2026}) and determining exactly when this happens is an interesting open question.

\subsection{The quantum Gromov-Hausdorff distance}\label{sec:qgh-dist}
One of the main features of Rieffel's theory of compact quantum metric spaces is that it admits a generalisation of the classical Gromov-Hausdorff distance, which can be employed to put heuristic statements in the physics literature into a rigorous mathematical framework, {see \cite{Rie:GHD,Rie:MSG}. Rieffel's original definition of the \emph{quantum Gromov-Hausdorff distance} is formulated in terms of order unit spaces whereas we are working with operator systems in the present paper. However, if $(X,L)$ is a compact quantum metric space, in the sense of Definition \ref{def:cqms}, we obtain an order unit space
\[
X_{\sa} := \big\{ x \in X \mid x = x^* \big\}
\]
and our seminorm $L$ restricts to a seminorm $L_\sa \colon X_\sa \to [0,\infty)$. The pair $(X_\sa, L_\sa)$ is then a compact quantum metric space in the order unit sense studied by Rieffel. In this respect, we emphasise} that the restriction map 
\[
(\C S(X), d_L) \to \big(\C S(X_\sa), d_{L_\sa} \big)
\]
is an affine, bijective isometry (see e.g.~\cite[Section 2.1]{KaadKyed2022} for a detailed discussion on this).
%

Consider now two compact quantum metric spaces $(X,L)$ and $(Y, K)$, where $X$ and $Y$ are operator systems.

\begin{dfn}
  A slip-norm $M \colon X \op Y \to [0,\infty)$ is said to be \emph{admissible}, if the pair $\big( X \op Y, M \big)$ is a compact quantum metric space and the two quotient seminorms induced from $M_\sa$ via the coordinate projections
    \[
X_\sa \op Y_\sa \to X_\sa \, \, \mbox{ and } \, \, \, X_\sa \op Y_\sa \to Y_\sa 
\]
agree with $L_\sa$ and $K_\sa$, respectively.
\end{dfn}

In the case where $M \colon X \op Y \to [0,\infty)$ is an admissible slip-norm, the two coordinate projections induce two isometric affine maps at the level of state spaces
  \[
\C S(X) \to \C S(X \op Y) \, \, \T{ and } \, \, \, \C S(Y) \to \C S(X \op Y) .
\]
Suppressing these isometries we may thus measure the Hausdorff distance $\T{dist}_H^{d_M}\big(\C S(X), \C S(Y)\big)$ between the two compact subsets $\C S(X)$ and $\C S(Y)$ of the state space $\C S(X \op Y)$ equipped with the Monge-Kantorovich metric $d_M$.

\begin{dfn}\label{d:qdist}
  The \emph{quantum Gromov-Hausdorff distance} between the compact quantum metric spaces $(X,L)$ and $(Y,K)$ is defined as the infimum
  \[
  \begin{split}
  & \distq\big( (X,L); (Y,K) \big) \\
    & \q := \inf\big\{ \T{dist}_H^{d_M}\big(\C S(X), \C S(Y)\big) \mid M \colon X \op Y \to [0,\infty) \T{ admissible} \big\} .
  \end{split}
  \]
\end{dfn}

The fact that the above notion of quantum Gromov-Hausdorff distance recovers Rieffel's original definition at the level of the underlying order unit spaces can be found as \cite[Lemma 2.2.2]{KaadKyed2022}.

Later on in this paper, we shall need the following result, which has already appeared in various forms in the literature, see e.g.~\cite{Rie:GHD,walter:GH-convergence,Leimbach:PWT}. For a detailed proof adapted to the operator system setting and a slightly more general statement, see \cite[Corollary 2.2.5]{KaadKyed2022}.

\begin{proposition}\label{prop:qgh-estimate}
Let $(X, L)$ be a compact quantum metric space and let $Y\subseteq X$ be an operator subsystem. If there exist a unital positive $L$-contractive map $\beta \colon X \to Y$ and an $\varps>0$ such that
\[
\|x-\beta(x)\|\leq \varps \cdot L(x) \q \mbox{ for all } x \in X,
\]
then $\distq\big((X,L); (Y,L)\big)\leq \varps$.
\end{proposition}

\subsection{Quantum metrics on quantum projective spaces}\label{s:cqms-on-qproj}
The study of the quantum metric structure on $q$-deformations was initiated in the paper \cite{AgKa:PSM}, in which it is proven that the Podle{\'s} sphere $S_q^2$ becomes a spectral metric space when endowed with the D\c{a}browski-Sitarz spectral triple \cite{DaSi:DSP}. In the recent paper \cite{KaadMikkelsen2023}, the result from \cite{AgKa:PSM} is generalised to show that in fact all the quantum projective spaces $\B CP_q^\ell$ (the case $\ell=1$ corresponding to the Podle{\'s} sphere) are spectral metric spaces for the spectral triple discovered by D'Andrea and D\c{a}browski \cite{andrea-dabrowski} (building on the earlier work with Landi for $\B CP_q^2$ \cite{AnDaLa2008}). More precisely, for each $M\in \ZZ$ one has a Hilbert space $L^2(\Omega_M)$, the completion of the so-called  \emph{twisted anti-holomorphic forms} $\Omega_M$, a faithful representation of $C(\B CP_q^\ell)$ on $L^2(\Omega_M)$ and a selfadjoint unbounded operator $D_q$ on $L^2(\Omega_M)$ such that $(\C O(\B CP_q^\ell), L^2(\Omega_M), D_q)$ is a spectral triple. The main result in \cite{KaadMikkelsen2023} is now the following:


\begin{theorem}[{\cite{KaadMikkelsen2023}}]\label{thm:kaad-mikkelsen}
Suppose that $q \in (0,1)$. For every $\ell \in \B N$ and every $M\in \B Z$, the spectral triple  $\big(\Lip_{D_q}(C(\B CP_q^\ell)), L^2(\Omega_M), D_q\big)$ is a spectral metric space. 
\end{theorem}

By Theorem \ref{thm:rieffels-criterion}, it follows that the spectral triple $(\C O(\B CP_q^\ell), L^2(\Omega_M), D_q)$ is also a spectral metric space. The corresponding Lip-norm is denoted by $L_{D_q} \colon \C O(\B CP_q^\ell) \to [0,\infty)$.

  In this paper, we work with a slip-norm $L_q$ which is slightly different from $L_{D_q}$. To define it, we introduce the linear map
  \begin{equation}\label{eq:nabla}
  \Na_j \colon \C O(S_q^{2\ell + 1}) \to \C O(SU_q(N)) \q \Na_j(x) := q^{-1/2} (-q)^{-\ell + j - 1} \pa_{F_j \clc F_\ell K_\ell}(x)
  \end{equation}
  for all $j \in \{1,\ldots,\ell\}$. %


\begin{dfn}
  The slip-norm $L_q\colon \C O(\B CP_q^\ell) \to [0,\infty)$ is defined by setting
\[
L_q(x) := q \cd \max\Big\{ \Big\| \sum_{j = 1}^\ell \Na_j(x)^* \Na_j(x) \Big\|^{1/2},  \ \Big\| \sum_{j = 1}^\ell \Na_j(x^*)^* \Na_j(x^*) \Big\|^{1/2} \Big\},
\]
where the norm appearing is the $C^*$-norm on $C(SU_q(N))$.
\end{dfn}

Remark that the factor $q$ in the above definition is chosen to get the correct alignment with the Lip-norm coming from the D\c{a}browski-Sitarz spectral triple over the Podle\'s sphere, \cite{DaSi:DSP}. 

  To understand the relationship between $L_{D_q}$ and $L_q$, we need a bit more information about the spectral triple $(\C O(\B CP_q^\ell), L^2(\Omega_M), D_q)$. 
%
The selfadjoint unbounded operator $D_q$ is the closure of a symmetric unbounded operator $\ov{\pa} + \ov{\pa}^\da \colon \Om_M \to L^2(\Om_M)$. Moreover, the twisted antiholomorphic forms $\Om_M$ sit as a left $\C O(\B CP_q^\ell)$-submodule inside $\C O(SU_q(N)) \ot \La(\B C^\ell)$ and the Hilbert space structure on $L^2(\Om_M)$ comes from the Haar state on $\C O(SU_q(N))$ together with the usual Hilbert space structure on the exterior algebra $\La(\B C^\ell)$ associated to the standard orthonormal basis on $\B C^\ell$. The linear maps $\ov{\pa}$ and $\ov{\pa}^\da \colon \Om_M \to L^2(\Om_M)$ are then restrictions of linear maps
\begin{equation}\label{eq:partialoperator}
\ov{\pa} \T{ and } \ov{\pa}^\da \colon \C O(SU_q(N)) \ot \La(\B C^\ell) \to L^2(SU_q(N)) \ot \La(\B C^\ell) 
\end{equation}
which are related by the identity
\[
\binn{\ov{\pa}(\xi), \eta} = \binn{\xi, \ov{\pa}^\da(\eta)} \, \, \T{for all } \xi,\eta \in \C O(SU_q(N)) \ot \La(\B C^\ell) .
\]

The commutator between $\ov{\pa} \colon \Om_M \to L^2(\Om_M)$ and an element $x \in \C O(\B CP_q^\ell)$ can be computed explicitly in terms of the linear maps $\Na_j \colon \C O(\B CP_q^\ell) \to \C O(SU_q(N))$ and $q$-deformed exterior multiplication operators $\ep_j^q \colon \La(\B C^\ell) \to \La(\B C^\ell)$. The latter operators are defined as follows:
\[
\ep_j^q( e_{i_1} \wlw e_{i_k}) := q^{-|I \cap \{1,\ldots,j\}| } \cd e_j \we e_{i_1} \wlw e_{i_k}  ,
\]
where $1 \leq i_1 < i_2 < \ldots < i_k \leq \ell$ and the notation $|I \cap \{1,\ldots,j\}|$ refers to the number of elements in $I = \{i_1,\ldots,i_k\}$ which are less than or equal to $j$. By \cite[Lemma 3.6]{KaadMikkelsen2023} (see also \cite[Lemma 5.7]{andrea-dabrowski}) we have the formula
\begin{equation}\label{eq:commutatorexplicit}
[\ov{\pa},x] = - q^{1/2} \sum_{j = 1}^\ell \Na_j(x) \ot \ep_j^q \colon \Om_M \to L^2(\Om_M) .
\end{equation}

\begin{proposition}\label{p:quantummetricCPq}
It holds that $L_{D_q}(x) \leq 2 q^{-1/2} \big(\sum_{j = 1}^\ell q^{-j + 1}\big) \cdot L_q(x)$ for all $x \in \C O(\B CP_q^\ell)$. In particular, we get that $\big( \C O(\B CP_q^\ell), L_q \big)$ is a compact quantum metric space for $q \in (0,1)$. 
\end{proposition}
\begin{proof}
  By \eqref{eq:partialoperator} we get that
  \begin{equation}\label{eq:daggeradjoint}
L_{D_q}(x) \leq \| [\ov{\pa},x] \| + \| [\ov{\pa}^\da,x] \| = \| [\ov{\pa},x] \| + \| [\ov{\pa},x^*] \|,
\end{equation}
where the norm appearing is the operator norm of bounded operators on $L^2(\Om_M)$. Since $L_q$ is a slip-norm we see from \eqref{eq:daggeradjoint} that it suffices to show that $\| [\ov{\pa},x] \| \leq q^{-1/2} \sum_{j = 1}^\ell  q^{-j+1} L_q(x)$. However, since $L^2(\Om_M)$ is a closed subspace of $L^2( SU_q(N)) \ot \La(\B C^\ell)$ we obtain from \eqref{eq:commutatorexplicit} that
\[
\| [\ov{\pa},x] \| \leq q^{1/2} \sum_{j = 1}^\ell \| \Na_j(x) \| \cd \| \ep_j^q \|,
\]
where the norms appearing on the right hand side are the $C^*$-norm on $C(SU_q(N))$ and the operator norm of $\ep_j^q : \La(\B C^\ell) \to \La(\B C^\ell)$, respectively. The relevant inequality now follows since $\| \ep_j^q \| = q^{-j+1}$ and since $\| \Na_j(x)\| \leq q^{-1} \cd L_q(x)$.

The fact that $\big( \C O(\B CP_q^\ell), L_q \big)$ is a compact quantum metric space for $q \in (0,1)$ is a consequence of the inequality we have just proved together with Theorem \ref{thm:rieffels-criterion} and Theorem \ref{thm:kaad-mikkelsen}.  
\end{proof}

We are going to see later on, in Section \ref{s:fubinistudy}, that $\big( \C O(\B CP_q^\ell), L_q \big)$ is also a compact quantum metric space for $q = 1$.
%

It will be convenient for us to express the quantity $L_q(x)$ as the $C^*$-norm of a single element. To obtain such a description, for every $j \in \{1,\ldots,\ell\}$ we introduce the linear map
\begin{equation}\label{eq:nablabar}
\ov{\Na}_j \colon \C O(S_q^{2\ell + 1}) \to \C O(SU_q(N)) \q \ov{\Na}_j(x) := - q^{-1/2} \pa_{E_j \clc E_\ell K_\ell^{-1}}(x)
\end{equation}
and record that the relation
\begin{equation}\label{eq:nablastar}
\ov{\Na}_j(x) = -\Na_j(x^*)^* \q x \in \C O(S_q^{2\ell + 1})
\end{equation}
follows immediately from Theorem \ref{thm:hopf-on-quantum-enveloping} and Lemma \ref{lem:general-formulas-for-left-and-right}. We may then define the linear map
\begin{equation}\label{eq:defleftderiv}
d \colon \C O(S_q^{2\ell + 1}) \to \B M_N\big( \C O(SU_q(N)) \big) \q d(x) := \ma{cc}{0 & q \cd \Na(x) \\ q \cd \ov{\Na}(x) & 0} ,
\end{equation}
where it is understood that the last column and the last row of $d(x)$ are respectively given by
\[
q \cd \sum_{j = 1}^\ell e_{jN} \cd \Na_j(x)  \, \, \T{ and } \, \, \, q \cd \sum_{j = 1}^\ell e_{Nj} \cd \ov{\Na}_j(x)  .
\]
All the remaining entries in $d(x)$ are equal to zero. The next lemma is a consequence of \eqref{eq:nablastar} and the definition of the slip-norm $L_q \colon \C O(\B CP_q^\ell) \to [0,\infty)$. The norm appearing is the $C^*$-norm on $\B M_N\big(C(SU_q(N))\big)$. 

  \begin{lemma}\label{lem:Lip-norm-in-matrices}
We have the identity $L_q(x) = \| d(x) \|$ for all $x \in \C O(\B CP_q^\ell)$.
  \end{lemma}

  \begin{proposition}\label{p:twistsphere}
    For every $j \in \{1,\ldots,\ell\}$ it holds that $\Na_j$ and $\ov{\Na}_j \colon \C O(S_q^{2\ell + 1}) \to \C O(SU_q(N))$ are twisted derivations in so far that
    \[
    \Na_j(x \cd y) = \Na_j(x) \cd y  + \pa_{K_\ell^2}(x) \cd \Na_j(y) \, \, \mbox{ and } \, \, \,
    \ov{\Na}_j(x \cd y) = \ov{\Na}_j(x) \cd \pa_{K_\ell^{-2}}(y) + x \cd \ov{\Na}_j(y) 
    \]
    for all $x,y \in \C O(S_q^{2\ell + 1})$.
  \end{proposition}
  \begin{proof}
The second identity follows from the first via an application of \eqref{eq:nablastar}. To prove the first identity we first observe that Lemma \ref{l:leibnizI} and Lemma \ref{l:deltaaction} entail that $\pa_{F_j}(z) = 0$ and $\pa_{K_j}(z) = z$ for all $z \in \C O(S_q^{2\ell + 1})$ and $j \in \{1,\ldots,\ell - 1\}$. Remark also that $\pa_{K_\ell}$ restricts to an automorphism of $\C O(S_q^{2\ell + 1})$. The first identity now follows from Lemma \ref{l:leibnizI}. 
  \end{proof}

\section{Relationship with the Fubini-Study metric}\label{s:fubinistudy}
Throughout this section, we fix the natural number $\ell \geq 1$ and put $N := \ell + 1$. We focus on the case where $q = 1$ and study the slip-norm $L_1 \colon \C O(\B CP^\ell) \to [0,\infty)$ on the unital $*$-algebra of regular functions on the complex projective space $\B CP^\ell$.

As described in Subsection \ref{sec:quantum-spheres-and-proj-spaces}, we define complex projective space $\B CP^\ell$ as the quotient space $S^{2\ell + 1}/S^1$ with respect to the circle action given by \eqref{eq:circleactionsphere}. We are also going to view complex projective space as a complex manifold, where the coordinate charts $\big\{ ( U^i, \varphi^i) \big\}_{i = 1}^N$ can be described as follows: For $i \in \{1,\ldots,N\}$, the open set $U^i \su \B CP^\ell$ is given by
$U^i := \big\{ [ \xi_1,\ldots,\xi_N] \mid \xi_i \neq 0 \big\}$ and the homeomorphism $\varphi^i \colon U^i \to \B C^\ell$ is defined by 
\begin{equation}\label{eq:coordinatechart}
\varphi^i := (\ze_1/\ze_i,\ldots,\ze_{i-1}/\ze_i,\ze_{i+1}/\ze_i,\ldots, \ze_N/\ze_i) . 
\end{equation}
The complex projective space becomes a Riemannian manifold when equipped with the classical Fubini-Study Riemannian metric. For every $i,j \in \{1,\ldots,N\}$ we put $p_{ij} := \ze_i \ze_j^*$. It is then convenient to describe the Fubini-Study Riemannian metric by the expression
\begin{equation}\label{eq:fubini-study}
\binn{d(p_{ij}), d(p_{nm})} = 2(\de_{ni} - p_{ni}) p_{jm} + 2(\de_{jm} - p_{jm}) p_{ni},
\end{equation}
where the exterior derivative $d$ sends the smooth complex-valued functions $C^\infty(\B CP^\ell)$ to the corresponding smooth complex-valued one-forms
$\Om^1(\B CP^\ell)$. Remark that the formula in \eqref{eq:fubini-study} can be derived by straightforward computations from more standard expressions for the Fubini-Study Riemannian metric given in terms of the coordinate charts in \eqref{eq:coordinatechart}. By convention, the pairing appearing in \eqref{eq:fubini-study} is given fibrewise on the complex cotangent space by the Fubini-Study Riemannian metric which we take to be anti-linear in the first variable. We emphasise that the Fubini-Study Riemannian metric is scaled in such a way that the quotient map from $S^{2\ell + 1}$ to $S^{2\ell + 1}/S^1 =\B C P^\ell$ becomes a Riemannian submersion once the unit sphere $S^{2\ell + 1} \su \B C^N$ is equipped with the standard round Riemannian metric. 

Recall that $p_{ij} = \ze_i \ze_j^*$ identifies with $z_i z_j^*$ under the $*$-isomorphism $\C O(\B CP^\ell) \cong \C O(\B CP_1^\ell)$.

\begin{lemma}\label{l:fubini-study-coordinate}
  We have the identity
  \[
\frac{1}{2}\binn{d(p_{ij}), d(p_{nm})} = \Na(p_{ij})^* \Na(p_{nm}) + \Na(p_{mn})^* \Na(p_{ji})
\]
for all $i,j,n,m \in \{1,\ldots,N\}$.
\end{lemma}
\begin{proof}
  It suffices to show that $\Na(p_{ij})^* \Na(p_{nm}) = (\de_{jm} - p_{jm})p_{ni}$. To this end, we apply Lemma \ref{l:deltaaction} and \eqref{eq:nablastar} to obtain that
\[
\Na_s(z_k) = 0 \, \, \T{ and } \, \, \,
\Na_s(z_k^*) = - \ov{\Na}_s(z_k)^*
= - \pa_{E_s \clc E_\ell}(z_k)^* = (-1)^{\ell - s} u_{sk}^*
\]
for all $s \in \{1,\ldots,\ell\}$ and all $k \in \{1,\ldots,N\}$. This entails that
\[
\begin{split}
\Na(p_{ij})^* \Na(p_{nm})
& = p_{ni} \Na(z_j^*)^* \Na(z_m^*)
= p_{ni}\sum_{s = 1}^\ell u_{sj} u_{sm}^* \\
& = p_{ni} (\de_{mj} - u_{Nj} u_{Nm}^*) = p_{ni}(\de_{jm} - p_{jm}). \qedhere
\end{split}
\]
\end{proof}

\begin{proposition}\label{p:fubini-study-general}
  It holds that
\begin{equation}\label{eq:fubini-study-generalI}
\frac{1}{2}\binn{df,dg} = \Na(f)^* \Na(g) + \Na(g^*)^* \Na(f^*)
\end{equation}
for all $f,g \in \C O(\B CP^\ell)$. In particular, if $f \in \C O(\B CP^\ell)$ is selfadjoint, then
\begin{equation}\label{eq:fubini-study-generalII}
\frac{1}{2} \| df\| = L_1(f) .
\end{equation}
\end{proposition}
\begin{proof}
For fixed $f \in \C O(\B CP^\ell)$, it holds that both of the two maps $g \mapsto \frac{1}{2}\binn{df,dg}$ and $g \mapsto \Na(f)^* \Na(g) + \Na(g^*)^* \Na(f^*)$ are derivations from $\C O(\B CP^\ell)$ to $\C O(SU(N))$. We moreover have that $\inn{dg,dh}^* = \inn{dh,dg}$ and similarly that
\[
\big( \Na(g)^* \Na(h) + \Na(h^*)^* \Na(g^*)\big)^* = \Na(h)^* \Na(g) + \Na(g^*)^* \Na(h^*)
\]
for all $g,h \in \C O(\B CP^\ell)$. It follows from these considerations that it suffices to verify the identity in \eqref{eq:fubini-study-generalI} in the case where $f = p_{ij}$ and $g = p_{nm}$ for some $i,j,n,m \in \{1,\ldots,N\}$. But this is exactly the statement of Lemma \ref{l:fubini-study-coordinate}.

Suppose now that $f \in \C O(\B CP^\ell)$ is selfadjoint. By \eqref{eq:fubini-study-generalI} we then obtain that
\[
\frac{1}{4} \| df \|^2 = \frac{1}{4} \| \inn{df,df} \| = \| \Na(f)^* \Na(f) \| = L_1(f)^2 . \qedhere
\]
\end{proof}

\begin{cor}\label{cor:Lip-norm-identitty-sa}
For every $f\in \C O(\B CP^\ell)$ with $f=f^*$ it holds that $L_1(f)=\frac{1}{2} L_{\OO{FS}}(f)$,  where  $L_{\OO{FS}}(f)$ denotes the Lipschitz constant of $f$ computed with respect to the Fubini-Study metric on $\B CP^\ell$.
\end{cor}
\begin{proof}
  This is a consequence of Proposition \ref{p:fubini-study-general} and standard results about Riemannian manifolds. In fact, for any compact and connected Riemannian manifold $M$ and any smooth real-valued function $f \colon M \to \B R$ it holds that $\| df\| = L_{d_g}(f)$, where the right hand side refers to the Lipschitz constant of $f$ computed with respect to the metric $d_g$ on $M$ coming from the Riemannian metric $g$. The inequality $L_{d_g}(f) \leq \| df\|$ follows by definition of the metric $d_g$ since $M$ is connected. The other inequality $\| df \| \leq L_{d_g}(f)$ is more subtle and can be proved by using the exponential map, see e.g. \cite[Theorem 5.5.4]{Petersen:RieGeo}. In fact, for a point $p \in M$ and an $\ep > 0$ chosen such that $\exp_p \colon \B B(0,\ep) \to U \su M$ is a diffeomorphism onto its image, it can be verified that
  \[
| df(v) | = \lim_{t \to 0} \Big| \frac{f(\exp_p( tv)) - f(p)}{d_g( \exp(tv),p)} \Big| \cd \| v \| \leq L_{d_g}(f) \cd \| v \| 
\]
for every real tangent vector $v \in \B B(0,\ep) \sem \{0\}$.
\end{proof}

\begin{cor}\label{cor:cqms-when-q=1}
The pair $(\C O(\B CP^\ell), L_1)$ is a compact quantum metric space.
\end{cor}
\begin{proof}
  Since $(\B CP^\ell, d_{\OO{FS}})$ is a compact metric space, the pair $\big( \C O(\B CP^\ell), L_{\OO{FS}} )$ is a compact quantum metric space, {see the discussion in Example \ref{ex:commutative}}. We now obtain from Corollary \ref{cor:Lip-norm-identitty-sa} that
    $L_{\OO{FS}}(f) \leq  {2} L_1\big( (f+f^*)/2\big) + {2} L_1\big( (f - f^*)/2\big) \leq {4} L_1(f)$ for all $f \in \C O(\B CP^\ell)$ and hence, by Theorem \ref{thm:rieffels-criterion}, that $\big( \C O(\B CP^\ell), L_1\big)$ is a compact quantum metric space as well.
\end{proof}

%

 \section{Conjugating the derivation}\label{s:conjugation}
 This section contains the main body of work in the present paper, the point of which is to prove that the Berezin transform, to be introduced in Section \ref{sec:fuzzy}, is in fact a contraction for the slip-norm $L_q$. The key to proving this,  is to show that upon conjugating the linear map $d\colon \C O(\B CP_q^\ell)\to \B M_N\big(\C O(SU_q(N))\big)$ by a suitable unitary $v$, the resulting map can be described using the \emph{right} action
\[
\delta \colon \C U_q(\G{u}(N)) \to \T{End}_{\B C}\big( \C O(U_q(N)) \big)
\]
in contrast to the \emph{left} action
\[
\pa \colon \C U_q(\G{su}(N)) \to \T{End}_{\B C}\big( \C O(SU_q(N)) \big),
\]
used to define $d$; see Theorem \ref{thm:conj-in-terms-of-right-action} for a precise statement. The proof of Theorem \ref{thm:conj-in-terms-of-right-action} will take up the remainder of this section. We begin by defining the unitary $v \in \B M_N\big(\C O(SU_q(N))\big)$ alluded to above. 

Throughout this section we fix the deformation parameter $q \in (0,1]$ and the natural number $\ell \in \B N$. As usual, we put $N := \ell + 1$.

\subsection{The conjugating unitary}
Define the matrix $v \in \B M_N\big(\C O(SU_q(N))\big)$ by putting
\begin{equation}\label{eq:defveeI}
v_{ij} := (-q)^{i-j} u_{ij}^* \q \T{for all } i,j \in \{1,\ldots,N\} .
\end{equation}

\begin{lemma}\label{l:veecorep}
  It holds that $v$ is a corepresentation unitary in so far that $v$ is unitary and we have the identities
  \[
\De(v_{ij}) = \sum_{k = 1}^N v_{ik} \ot v_{kj} \, \, \mbox{ and } \, \, \, \epsilon(v_{ij}) = \de_{ij} .
  \]
\end{lemma}
\begin{proof}
The fact that $v$ is unitary is a consequence of \cite[Formulae (1.16.a) and (1.16.b)]{NYM:FRQ} and the remaining identities follow since $u$ is corepresentation unitary and both $\De$ and $\epsilon$ are unital $*$-homomorphisms.
\end{proof}

The following lemma already appeared in \cite[Section 5]{KaadMikkelsen2023} for $q\in (0,1)$. Since this result plays a pivotal role in the proof of Theorem \ref{thm:conj-in-terms-of-right-action} we present the details and include the case where $q = 1$. 

\begin{lemma}
For every $j \in \{1,\ldots,N\}$, the $j^{\T{th}}$ column $v_{\bullet j}$ in $v$ can be rewritten as
\begin{equation}\label{eq:jthcolumn}
v_{\bullet j} = (-q)^{N-j} \cd \pma{ \Na(z_j^*) \\ z_j^* } 
\end{equation}
\end{lemma}
\begin{proof}
  By definition of $v$, we have that $v_{Nj} = (-q)^{N-j} z_j^*$. Let thus $i\in \{1,\dots, \ell\}$ be fixed and apply Lemma \ref{l:deltaaction} and \eqref{eq:nablastar} to obtain that
  \[
\Na_i(z_j^*) = - \ov{\Na}_i(z_j)^* = q^{-1/2} \pa_{E_i \ldots E_\ell K_\ell^{-1}}(u_{Nj})^* = (-q)^{-N + i} u_{ij}^* = (-q)^{j-N} v_{ij} . \qedhere
  \]
\end{proof}

In the remainder of this section, we carry out an analysis of the operation $v^*d(-)v$, the point of which is to show that there exists a matrix $D\in \B M_N\big(\C U_q(\G{u}(N))\big)$ such that
\[
v^*d(x)v=\delta_D(x) \q \T{for all } x \in \C O(\B CP_q^\ell),
\]
see Theorem \ref{thm:conj-in-terms-of-right-action}. This identity will furnish an important ingredient in obtaining fuzzy approximations (see Section \ref{sec:fuzzy}) for quantum projective space, which, in turn, will lead us to the main result (Theorem \ref{thm:main-cont-result}) of this paper. 
In the subsection to follow, we define and analyse the matrix $D$ which we refer to as the \emph{Dirac element}.






\subsection{Iterated commutators and the Dirac element} We remind the reader about our convention that for $q=1$, the symbol $K_i$ simply denotes the unit in $\C U_1(\G{u}(N))$. We first introduce the following element:
\[
M := K_2\cdot K_3^2 \clc K_N^\ell \in \C U_q(\G{u}(N))
\]
Remark that $M$ is group-like and commutes with all the generators for $\C U_q(\G{u}(N))$ except for $E_1$. In this respect, we record that
\[
M E_1 = q^{-\frac{1}{2}} E_1 M \, \, \T{ and } \, \, \, M F_1 = q^{\frac{1}{2}} F_1 M  . 
\]
It will furthermore be notationally convenient to introduce the so-called $q$-commutators:

\begin{dfn}
  For an algebra $\C A$ over the complex numbers and two elements $X,Y \in \C A$ we apply the notation
  \[
[X,Y]_q := XY - q Y X
\]
for the $q$-commutator.
\end{dfn}

For every $i,j \in \{1,\ldots,\ell\}$ with $i \leq j$ we introduce the iterated $q$-commutators $E(i,j)$ and $F(i,j)$ in $\C U_q(\G{u}(N))$ via the following recursive procedure:
\begin{equation}\label{eq:iterateddef}
\begin{split}
  E(j,j) & := E_j \q  , \, \, \q  E(i,j) := \big[ E_i, E(i+1,j)\big]_q \q  \T{for } i < j \q \T{and} \\
F(j,j) & := F_j \q , \, \, \q F(i,j) := \big[F_i, F(i+1,j)\big]_q \q \, \, \T{for } i < j .
\end{split}
\end{equation}
Lastly, for every $i,j \in \{1,\ldots,N\}$ with $i \leq j$ we define group-like invertible elements in $\C U_q(\G{u}(N))$ by putting
\[
K(i,j) := K_i \clc K_j \quad \text{ and } \quad  K(0,1) := 1 .
\]
Before continuing, we pause to investigate some related actions on the generators $z_1,\ldots,z_N$ for the quantum sphere $\C O(S_q^{2\ell + 1})$. Notice that we are here tacitly identifying $\C O(S_q^{2\ell + 1})$ with the unital $*$-subalgebra $\C O(U_q(N))$ generated by $w_1,\ldots,w_N$, see Proposition \ref{p:sphereinU}. In the same way, we shall often identity $\C O(\B CP_q^\ell)$ with a unital $*$-subalgebra of $\C O(U_q(N))$ without further notice.

In the next lemma, we only list the non-trivial values of the actions for $\de_{F(i,j)}$ and $\de_{E(i,j)}$. 

\begin{lemma}\label{l:diracentryI}
  Let $k,n \in \{1,\ldots,N\}$ and $1 \leq i \leq j \leq \ell$ be given. We have the formulae:
\begin{align*}
 \de_{F(i,j)}(z_{j+1}) & = (-q)^{2(j-i) + 1} z_i  &    \pa_{F(i,j)}(z_k) & = 0  \\
\de_{E(i,j)}(z_i) &= (-q)^{i-j - 1} z_{j+1} &  \pa_{E(i,j)}(z_k) &= \de_{j\ell} \cd (-q)^{i - N} x_{ik} \ot 1 \\
  \de_{M \cd K(1,n-1)}(z_k) & = q^{\frac{1}{2}(1 - \de_{kn})} z_k & \pa_{M \cd K(1,n-1)}(z_k) & = q^{\frac{1}{2}(1- \de_{Nn})} z_k .
  \end{align*}
  Moreover, for $q = 1$ it holds that
  \[
\begin{split}
  \sum_{m=1}^{n-1} m \cd \de_{H_m}(z_k) + \sum_{m = n}^N (m-1) \cd \de_{H_m}(z_k) & = (1 - \de_{kn}) z_k \\
  \sum_{m=1}^{n-1} m \cd \pa_{H_m}(z_k) + \sum_{m = n}^N (m-1) \cd \pa_{H_m}(z_k) & = (1 - \de_{Nn}) z_k .
\end{split}
\]
  %
\end{lemma}
\begin{proof}
  The first six formulae follow from the definitions of $\pa$ and $\de$ because of the expressions
  \[
  \begin{split}
  (\pi \ci S^{-1})(F(i,j)) & = (-q)^{2(j-i) + 1} \cd e_{i,j+1} \\
  (\pi \ci S^{-1})(E(i,j)) &= (-q)^{i-j - 1} \cd e_{j+1,i} \\
    (\pi \ci S^{-1})(M \cd K(1,n-1)) & = q^{\frac{1}{2}} \cd 1_N + (1 - q^{\frac{1}{2}}) \cd e_{nn} .
    \end{split}
  \]
We remark that the best way of verifying the first two of these identities is to use that the map $\eta \mapsto \pi(S^{-1} \eta)^T$ is a unital algebra homomorphism from $\C U_q(\G{u}(N))$ to $\B M_N(\B C)$. The remaining two formulae (where $q = 1$) follow from the expression
\[
(\pi \ci S^{-1})\big( \sum_{m = 1}^{n-1} m H_m + \sum_{m = n}^N (m-1) H_m\big) = 1_N - e_{nn} . \qedhere
\]
\end{proof}

\begin{dfn}\label{d:diracdef}
  For $q \in (0,1)$, the \emph{Dirac element} $D \in \B M_N\big( \C U_q(\G{u}(N)) \big)$ is given by the entries
  \[
  D_{ij} := \fork{ccc}{ \frac{q}{1-q^2} \big(   (M  K(1,j-1))^{-2} - ( M  K(1,j-1))^2 \big) & \T{for} & i = j \\
   q \cd (-q)^{i-j}  ( M  K(1,i-1))^{-1} \cd F(i,j-1) \cd ( M  K(1,j-1))^{-1} & \T{for} & i < j \\
   -q \cd  M K(1,j-1) \cd E(j,i-1) \cd M  K(1,i-1) & \T{for} & i > j  } .
\]
For $q = 1$, we define the \emph{Dirac element} $D \in \B M_N\big( \C U_1(\G{u}(N)) \big)$ by the formula
\[
D_{ij} := \fork{ccc}{ \sum_{m = 1}^{j-1} m H_m + \sum_{m = j}^N (m-1) H_m & \T{for} & i = j \\
(-1)^{i-j} F(i,j-1) & \T{for} & i < j \\ - E(j,i-1) & \T{for} & i > j} .
\]
\end{dfn}

The Dirac element induces two linear maps, namely
\[
\pa_D \T{ and } \de_D \colon \C O(U_q(N)) \to \B M_N( SU_q(N) ) 
\]
given by the formulae $\pa_D(x)_{ij} := \big[ \pa_{D_{ij}}(x) \big]$ and $\de_D(x)_{ij} := \big[\de_{D_{ij}}(x) \big]$, where $[ \, \cd \, ]$ refers to the quotient map from $\C O(U_q(N))$ to $\C O(SU_q(N))$.

\begin{lemma}\label{l:starcompat}
  The Dirac element is skew-symmetric in so far that
  \begin{equation}\label{eq:stardiracentry}
S( D_{ij}^*) = - D_{ji} \q \mbox{for all } i,j \in \{1,\ldots,N\}.
\end{equation}
In particular, it holds that $\pa_D(x^*) = - \pa_D(x)^*$ and $\de_D(x^*) = - \de_D(x)^*$ for all $x \in \C O(U_q(N))$.
\end{lemma}
\begin{proof}
  The identity in \eqref{eq:stardiracentry} follows by observing that the map $x \mapsto S(x^*)$ is an anti-linear algebra homomorphism. Remark also that $S\big( (E(i,j-1))^*\big) = (-q)^{i-j} F(i,j-1)$ and $S\big( (F(i,j-1))^*\big) = (-q)^{j-i} E(i,j-1)$ for all $1 \leq i < j \leq N$. The remaining identities are now a consequence of Lemma \ref{lem:general-formulas-for-left-and-right}.
\end{proof}

\begin{proposition}\label{p:coincideprojective}
It holds that $\pa_D(x) = d(x)$ for all $x \in \C O(\B CP_q^\ell)$.
\end{proposition}
\begin{proof}
  Let $x \in \C O(\B CP_q^\ell)$. We first notice that Lemma \ref{l:deltaaction} entails $\pa_{E_j}(x) = 0 = \pa_{F_j}(x)$ for all $j \in \{1,\ldots,\ell-1\}$ and moreover that $\pa_{K_j}(x) = x$ for all $j \in \{1,\ldots,N\}$. In the case where $q = 1$ we moreover have that $\pa_{H_j}(x) = 0$ for all $j \in \{1,\ldots,N\}$. We thus get that all the entries for $\pa_D(x)$ are zero except for those sitting off the diagonal in the last row or in the last column. For $i \in \{1,\ldots,\ell\}$, the entry in position $(i,N)$ is given by
  \[
  \begin{split}
  \big[ \pa_{D_{iN}}(x) \big]
  & = \big[ q \cd (-q)^{i-N} \pa_{ (M \cd K(1,i-1))^{-1}} \pa_{F(i,\ell)}(x) \big] = q^{\frac{1}{2}} \big[ (-q)^{i-N} \pa_{F(i,\ell)}(x) \big] \\
  & = q^{\frac{1}{2}} \big[ (-q)^{i-N} \pa_{F_i \clc F_\ell}(x) \big] = q \cd \Na_i(x) .
  \end{split}
  \]
  A similar computation also shows that $\big[\pa_{D_{Nj}}(x)] = q \cd \ov{\Na}_j(x)$ for all $j \in \{1,\ldots,\ell\}$.  Alternatively, this relation can be proved using \eqref{eq:nablastar} and Lemma \ref{l:starcompat}.
\end{proof}

We now evaluate our two linear maps $\pa_D$ and $\de_D$ on the generators $z_1,\ldots,z_N$ for the quantum sphere $\C O(S_q^{2\ell + 1})$. The result can be proved by going through the various cases and carefully applying Lemma \ref{l:diracentryI}. 

\begin{lemma}\label{l:diracentryII}
  Let $k \in \{1,\ldots,N\}$. We have the formulae
  \[
  \de_{D_{ij}}(z_k) =
  \fork{ccc}{ (1 - \de_{kj}) \cd z_k & \T{for} & i = j \\
  \de_{kj} \cd (-q)^{j-i-1} \cd z_i & \T{for} & i < j \\
  \de_{kj} \cd (-q)^{j-i+1} \cd z_i & \T{for} & i > j} .
  \]
  It moreover holds that
  \[
  \pa_{D_{ij}}(z_k) =
  \fork{ccc}{ (1 - \de_{Nj}) \cd z_k & \T{for} & i = j \\
    0 & \T{for} & i < j \\
\de_{iN} \cd (-q)^{j-\ell} \cd x_{jk} \ot 1 & \T{for} & i > j }.
  \]
  \end{lemma}






\subsection{Coproducts of iterated commutators} 
To get a better understanding of the algebraic properties of the Dirac element, we now present two formulae for the coproduct of the iterated $q$-commutators introduced in \eqref{eq:iterateddef}. The result is well known and can for example be derived from \cite[Lemma 3.15]{andrea-dabrowski}. We present a few comments on how this derivation can be carried out in the proof of the next lemma.

\begin{lemma}\label{l:coprodite}
  Let $i,j \in \{1,\ldots,\ell\}$ with $i \leq j$. We have the following two formulae
 \begin{equation}\label{eq:coprodite}
    \begin{split}
 \De\big(E(i,j)\big) & = E(i,j) \ot K(i,j) + K(i,j)^{-1} \ot E(i,j) \\
& \q + (1 - q^2) \cd \sum_{m = i+1}^j  E(i,m-1) \cd K(m,j)^{-1} \ot K(i,m-1) \cd E(m,j) \\ 
\De\big(F(i,j)\big) & = F(i,j) \ot K(i,j) + K(i,j)^{-1} \ot F(i,j) \\
& \q + (1 - q^2) \cd \sum_{m = i+1}^j K(i,m-1)^{-1} \cd F(m,j) \ot F(i,m-1) \cd K(m,j) .
\end{split}
\end{equation}
\end{lemma}
\begin{proof}
In the proof of \cite[Lemma 3.15]{andrea-dabrowski}, the authors compute the coproduct of an element $M_{i,j} \in \C U_q(\G{su}(N))$ and it suffices to remark that $M_{i,j}^* = (-q)^{i-j} \cd F(i,j)$ to obtain a proof of the second identity in \eqref{eq:coprodite}. The first identity in \eqref{eq:coprodite} follows from the second one by observing that $(-q)^{j-i+1} \cd E(i,j) = S( F(i,j)^*)$.
\end{proof}

In the case where $q = 1$, an immediate consequence of Lemma \ref{l:coprodite} is that the operations $\pa_D$ and $\de_D \colon \C O(U_1(N)) \to \B M_N(SU_1(N))$ satisfy the Leibniz rule:
\begin{equation}\label{eq:leibnizqone}
\pa_D(xy) = [x] \cd \pa_D(y) + \pa_D(x) \cd [y] \, \, \T{ and } \, \, \,
\de_D(xy) = [x] \cd \de_D(y) + \de_D(x) \cd [y],
\end{equation}
where we recall that $[\, \cd \,]$ denotes the quotient map from $\C O(U_1(N))$ to $\C O(SU_1(N))$. In the case where $q \neq 1$, we also see from Lemma \ref{l:coprodite} that the situation is more complicated and in Subsection \ref{ss:grouplike} we shall derive a twisted version of the Leibniz rule which is valid for $q \neq 1$.






\subsection{The commutative case}
In this short intermediate subsection we prove our main theorem regarding the relationship between $\pa_D$ and $\de_D$ in the special case where $q = 1$. 

\begin{theorem}\label{t:conjrightcommu}
  Suppose that $q = 1$. We have the identity
  \begin{equation}\label{eq:commupadel}
v^*  \pa_D(x)  v =  \de_D(x)  \q \mbox{for all } x \in \C O(S_1^{2\ell + 1}) .
  \end{equation}
\end{theorem}
\begin{proof}
  Since the operations appearing on both sides of \eqref{eq:commupadel} satisfy the usual Leibniz rule, see \eqref{eq:leibnizqone}, and are compatible with the adjoint operation in the sense that the involution may be taken outside at the expense of introducing a sign, see Lemma \ref{l:starcompat}, it suffices to verify the identity in \eqref{eq:commupadel} for the generators $z_1,\ldots,z_N \in \C O(S_1^{2\ell + 1})$. Let $k \in \{1,\ldots,N\}$. An application of Lemma \ref{l:diracentryII} and a consultation of \eqref{eq:defveeI} show that
  \[
  \begin{split}
  \pa_D(z_k)
  & = z_k \cd 1_N + \sum_{j = 1}^N e_{Nj} (-1)^{j - \ell} u_{jk}
  = z_k \cd 1_N + (-1)^{k - \ell} \sum_{j = 1}^N e_{Nj} (v^*)_{kj} \\
  & = z_k \cd 1_N+ (-1)^{k - \ell} e_{Nk} \cd v^* .
  \end{split}
  \]
  This entails that the left hand side of \eqref{eq:commupadel} is given by
  \[
  \begin{split}
    v^* \pa_D(z_k) v
    & = z_k \cd 1_N + (-1)^{k - \ell} v^* \cd e_{Nk}
  = z_k \cd 1_N + (-1)^{k - \ell} \sum_{i = 1}^N (v^*)_{iN} e_{ik} \\
  & = z_k \cd 1_N - \sum_{i = 1}^N (-1)^{k-i} z_i e_{ik} .
  \end{split}
  \]
The identity in \eqref{eq:commupadel} now follows from one more application of Lemma \ref{l:diracentryII}.
\end{proof}

From now on we focus exclusively on the situation where $q \neq 1$.






\subsection{Group-like elements and the twisted Leibniz rule}\label{ss:grouplike}
Throughout this subsection, we suppose that $q \neq 1$. Up to a scalar, we are now going to express the transpose of the Dirac element $D \in \B M_N\big( \C U_q(\G{u}(N)) \big)$ as a difference of two group-like elements. As a consequence of this expression we obtain a twisted Leibniz rule for both of the operations $\pa_D$ and $\de_D$ associated to the Dirac element. \\

Define the invertible upper triangular matrix $Z \in \B M_N\big( \C U_q(\G{u}(N))\big)$ by putting
\[
\begin{split}
  Z_{jj} & := \big(M K(1,j-1) \big)^{-2} \q \T{and} \\
    Z_{ij} & := (-q)^{i-j}(1 - q^2) \cd \big(M  K(1,i-1) \big)^{-1} F(i,j-1) \big(M K(1,j-1)\big)^{-1}
    \, \, \, \T{for }  i < j .
\end{split}
\]
We also define the invertible lower triangular matrix $W \in \B M_N\big( \C U_q(\G{u}(N))\big)$ by the formulae
\[
  \begin{split}
W_{jj} & := \big(M K(1,j-1) \big)^2 \q \T{and} \\
W_{ij} & := (1 - q^2) \cd M K(1,j-1)  E(j,i-1) M K(1,i-1) \, \, \, \T{for }  i > j  .
\end{split}
\]
We may thus describe the Dirac element in the following way:
\begin{equation}\label{eq:diracdifference}
D = \frac{q}{1-q^2} (Z - W) .
\end{equation}
We moreover record that Lemma \ref{l:starcompat} entails that
\begin{equation}\label{eq:adjzetwee}
Z_{ij} = S(W_{ji}^*) .
\end{equation}

\begin{proposition}\label{p:grouplike}
  The transposed invertible matrices $Z^T$ and $W^T$ are group-like in the sense that
  \[
  \De\big( (Z^T)_{ij} \big) = \sum_{m = 1}^N (Z^T)_{im} \ot (Z^T)_{mj} \, \, \mbox{ and } \, \, \,
  \De\big( (W^T)_{ij} \big) = \sum_{m = 1}^N (W^T)_{im} \ot (W^T)_{mj} 
\]
for all $i,j \in \{1,\ldots,N\}$. 
\end{proposition}
\begin{proof}
We focus on proving the claim for the $W^T$. The corresponding claim for $Z^T$ then follows from similar arguments or by using \eqref{eq:adjzetwee}.
  
  The claim is immediate for the diagonal elements and the strictly lower triangular elements of $W^T$ (which are all zero). We therefore focus on the case where $i < j$. In this case, we apply Lemma \ref{l:coprodite} to compute that
  \[
  \begin{split}
  \De(W_{ji}) 
  & = (1 - q^2) \cd \big(M K(1,i-1) \ot M K(1,i-1)\big) \\ 
  & \q \cd \bigg(  E(i,j-1) \ot K(i,j-1) + K(i,j-1)^{-1} \ot E(i,j-1) \\
  & + (1 - q^2) \cd \sum_{m = i+1}^{j-1} E(i,m-1) K(m,j-1)^{-1} \ot K(i,m-1) E(m,j-1) \bigg) \\
& \qqq \q \cd \big( M K(1,j-1) \ot M K(1,j-1) \big) \\
  & = W_{ji} \ot W_{jj} + W_{ii} \ot W_{ji} + \sum_{m = i + 1}^{j-1} W_{mi} \ot W_{jm} \\
  & = \sum_{m = 1}^N (W^T)_{im} \ot (W^T)_{mj} . \qedhere
  \end{split}
\]
\end{proof}
As a consequence of Proposition \ref{p:grouplike} and Lemma \ref{lem:general-formulas-for-left-and-right} we now obtain that the linear maps 
$\de_Z$ and $\pa_Z \colon \C O(U_q(N)) \to \B M_N\big( \C O(SU_q(N)) \big)$ given by
\[
\de_Z(x)_{ij} := \big[ \de_{Z_{ij}}(x) \big] \, \, \T{ and } \, \, \, \pa_Z(x)_{ij} := \big[ \pa_{Z_{ij}}(x) \big]
\]
are in fact unital algebra homomorphisms. Similarly, we have the unital algebra homomorphisms $\de_W$ and $\pa_W \colon \C O(U_q(N)) \to \B M_N\big( \C O(SU_q(N)) \big)$ which by \eqref{eq:adjzetwee} are related to $\de_Z$ and $\pa_Z$ via the formulae
\[
\de_Z(x^*) = \de_W(x)^* \, \, \T{ and } \, \, \, \pa_Z(x^*) = \pa_W(x)^* .
\]
The result of the next proposition now follows immediately from \eqref{eq:diracdifference}. Indeed, up to a scaling factor, we have that both $\de_D$ and $\pa_D$ is a difference of two algebra homomorphisms.

\begin{proposition}
  The maps $\de_D$ and $\pa_D \colon \C O(U_q(N)) \to \B M_N\big( \C O(SU_q(N)) \big)$ satisfy the following twisted Leibniz rules:
  \[
\de_D(xy) = \de_D(x) \de_Z(y) + \de_W(x) \de_D(y) \, \, \mbox{ and } \, \, \, \pa_D(xy) = \pa_D(x) \pa_Z(y) + \pa_W(x) \pa_D(y) .
  \]
\end{proposition}

We end this subsection by computing how the algebra homomorphisms induced by $Z$ and $W$ act on the generators $z_1,\ldots,z_N$ for the quantum sphere $\C O(S_q^{2\ell + 1})$. The claimed formulae follow by an application of Lemma \ref{l:diracentryI} and Lemma \ref{l:diracentryII} together with the description of the Dirac element from \eqref{eq:diracdifference}. 

\begin{lemma}\label{l:actiongenerators}
Let $k \in \{1,\ldots,N\}$. We have the four formulae
  \[
  \begin{split}
    \pa_Z(z_k) & = z_k \cd \sum_{j = 1}^N q^{\de_{jN} -1} \cd e_{jj}  \\
    \pa_W(z_k) & = z_k \cd \sum_{j = 1}^N q^{1 - \de_{jN}} e_{jj}
    + (1-q^2) \cd \sum_{j = 1}^\ell (-q)^{j-N} u_{jk} \cd e_{Nj} \\
    \de_Z(z_k) & =  z_k \cd \sum_{j = 1}^N q^{\de_{jk} - 1} e_{jj} - q^{-2}(1 - q^2) \cd \sum_{i = 1}^{k-1} (-q)^{k-i} z_i \cd e_{ik}  \\
    \de_W(z_k) & = z_k \cd \sum_{j = 1}^N q^{1 - \de_{jk}} e_{jj} + (1 - q^2) \cd \sum_{i = k+1}^N (-q)^{k-i} z_i \cd e_{ik} .
  \end{split}
  \]
\end{lemma}






\subsection{Intertwining properties and main theorem}
Throughout this subsection, we remain in the setting where $q \neq 1$. The main goal is to show that the unitary $v$ intertwines the two twisted derivations $\pa_D$ and $\de_D$ in the sense that $v^* \pa_D(x) v = \de_D(x)$ for all $x \in \C O(S_q^{2\ell + 1})$. In fact, we are going to prove this key identity by showing that the unitary $v$ intertwines the algebra homomorphisms $\pa_Z$ and $\de_Z$ (and hence also the algebra homomorphisms $\pa_W$ and $\de_W$). We start out by establishing the intertwining property for the generators of the quantum sphere $\C O(S_q^{2\ell + 1})$.

\begin{lemma}\label{l:zetzet}
It holds that $v^* \pa_Z(z_k) v = \de_Z(z_k)$ for all $k \in \{1,\ldots,N\}$.
\end{lemma}
\begin{proof}
First notice that $\Na(z_k) = 0$ and that $\pa_Z(z_k)$ agrees with $e_{NN}{\red z_k} + \sum_{j = 1}^\ell \pa_{K_\ell^2}(z_k) e_{jj}$ by Lemma \ref{l:deltaaction} and Lemma \ref{l:actiongenerators}. Let now $j \in \{1,\ldots,N\}$ be given. For $j \neq k$, we obtain from Proposition \ref{p:identifyquantumsphere}, Proposition \ref{p:twistsphere} and \eqref{eq:jthcolumn} that
\[
\begin{split}
  \pa_Z(z_k) v_{\bullet j}
  & = (-q)^{N-j} \cd \pma{\pa_{K_\ell^2}(z_k) \Na(z_j^*) \\ z_k z_j^* }
  = (-q)^{N-j} \cd \pma{\Na(z_k z_j^*) \\ z_k z_j^* } \\
  & = (-q)^{N-j} q^{-1} \cd \pma{ \Na(z_j^* z_k) \\ z_j^* z_k } =  v_{\bullet j} \cd q^{-1} z_k .
  \end{split}
\]
To take care of the case where $j = k$ we record the basic relation
\[
z_k z_k^* = z_k^* z_k - q^{-2} (1 - q^2) \sum_{i = 1}^{k-1} q^{2(k - i)} z_i^* z_i
\]
which follows from \eqref{eq:sphererel} by an induction argument. We then obtain from Proposition \ref{p:twistsphere} and \eqref{eq:jthcolumn} that
\[
\begin{split}
\pa_Z(z_k) v_{\bullet k}
& = (-q)^{N-k} \cd \pma{\pa_{K_\ell^2}(z_k)  \Na(z_k^*) \\ z_k z_k^* }
= (-q)^{N-k} \cd \pma{\Na(z_k z_k^*) \\ z_k z_k^* } \\
& = (-q)^{N-k} \cd \pma{ \Na(z_k^*) z_k \\ z_k^* z_k } - (-q)^{N-k} \cd q^{-2} (1 - q^2) \sum_{i = 1}^{k-1} q^{2(k - i)}\pma{ \Na(z_i^*) z_i \\ z_i^* z_i} \\
& = v_{\bullet k} z_k - q^{-2} (1 - q^2) \sum_{i = 1}^{k-1} (-q)^{k- i} \cd v_{\bullet i} z_i .
\end{split}
\]
The result of the lemma now follows from Lemma \ref{l:actiongenerators} since $v^* v_{\bullet m} = e_m$ for all $m \in \{1,\ldots,N\}$.
\end{proof}

We are now ready to show that $v$ intertwines the relevant algebra homomorphisms when the input belongs to the quantum sphere $\C O(S_q^{2\ell + 1})$.

\begin{proposition}\label{p:intertwining}
We have the formulae $v^* \pa_Z(x) v = \de_Z(x)$ and $v^* \pa_W(x) v = \de_W(x)$ for all $x \in \C O(S_q^{2\ell + 1})$.
\end{proposition}
\begin{proof}
  Since all the four operations are algebra homomorphisms which are compatible with the adjoint operation in the sense that
  \[
v^* \pa_Z(x^*) v = \big( v^* \pa_W(x) v \big)^* \, \, \T{ and } \, \, \, \de_Z(x^*) = \de_W(x)^* 
\]
it suffices to fix a $k \in \{1,\ldots,N\}$ and show that $v^* \pa_Z(z_k) v = \de_Z(z_k)$ and $v^* \pa_W(z_k) v = \de_W(z_k)$. The first of these two relations was already established in Lemma \ref{l:zetzet} and we therefore focus on showing that $v^* \pa_W(z_k) v = \de_W(z_k)$. To this end, we remark that Lemma \ref{l:actiongenerators} and the fact that $(v^*)_{ij} = u_{ji} (-q)^{j-i}$ (see \eqref{eq:defveeI}) entail that
\[
\begin{split}
\pa_W(z_k)
& = q^2 \pa_Z(z_k) + (1 - q^2) \sum_{j = 1}^N (-q)^{j-N} u_{jk} \cd e_{Nj} \\
& = q^2 \pa_Z(z_k) + (1 - q^2) (-q)^{k-N} \sum_{j = 1}^N (v^*)_{kj} \cd e_{Nj} \\
& = q^2 \pa_Z(z_k) + (1 - q^2) (-q)^{k-N} e_{Nk} \cd v^* .
\end{split}
\]
An application of Lemma \ref{l:zetzet} then shows that
\begin{equation}\label{eq:intertwining}
  \begin{split}
v^* \pa_W(z_k) v
& = q^2 \de_Z(z_k) + (1 - q^2) (-q)^{k-N} v^* \cd e_{Nk} \\
& = q^2 \de_Z(z_k) + (1 - q^2) \sum_{i = 1}^N (-q)^{k-i} z_i e_{ik} .
\end{split}
\end{equation}
We now use Lemma \ref{l:actiongenerators} one more time together with \eqref{eq:intertwining} to obtain that
\[
v^* \pa_W(z_k) v = q^2 \sum_{j = 1}^N q^{\de_{jk} - 1} z_k e_{jj} + (1 - q^2) \sum_{i = k}^N (-q)^{k-i} z_i e_{ik}
= \de_W(z_k) . \qedhere
\]
\end{proof}

The main result of this section is now a consequence of Proposition \ref{p:intertwining} and the expression from \eqref{eq:diracdifference} for the Dirac element $D = \frac{q}{1 - q^2} (Z - W)$.

\begin{theorem}\label{thm:conj-in-terms-of-right-action}
We have the formula $v^* \pa_D(x) v = \de_D(x)$ for all $x \in \C O(S_q^{2\ell + 1})$.
\end{theorem}






 \section{The quantum Berezin tranform}\label{sec:fuzzy}
The idea of approximating the classical 2-sphere with matrices (in this setting often referred to as \emph{fuzzy spheres}) originated in the physics literature, and was put into a rigorous mathematical framework by Rieffel in \cite{Rie:MSG}, where he proved that such an approximation takes place in the sense of quantum Gromov-Hausdorff convergence of compact quantum metric spaces. In \cite{AKK:Podcon}, a $q$-deformed analogue of this result was proven by showing that the Podle{\'s} sphere $\C O(S_q^2)$ can be approximated by a sequence {of} finite dimensional operator subsystems, which may therefore be thought of as $q$-deformed fuzzy spheres. This approximation was crucial in the proof that the Podle{\'s} spheres vary continuously in the deformation parameter{, see} \cite{AKK:Podcon}, and the aim of the present section is to provide similar fuzzy approximations of the higher dimensional quantum projective spaces. {The key to obtaining these fuzzy approximations is the so-called \emph{Berezin transform} for the quantum projective spaces, which already appeared in the paper \cite{KaadMikkelsen2023}. A version of the Berezin transform also played a prominent role in Rieffel's seminal proof \cite{Rie:MSG} of convergence of matrix algebras to the sphere.}\\

We fix the deformation parameter $q\in (0,1]$ together with the natural number $N\geq 2$ and put $\ell=N-1$ for the remainder of the present section. We recall that the notation $h \colon C(SU_q(N)) \to \B C$ refers to the Haar state.


\begin{dfn}[{\cite{KaadMikkelsen2023}}]\label{d:berezinstates}
For each $k\in \B N_0$, define the state $h_k\colon C(SU_q(N)) \to \B C$ by  
\[
h_k(x):= \frac{1}{h((z_N^*)^k(z_N)^*)}\cdot h\big((z_N^*)^k \cdot x \cdot (z_N)^k\big)
\]
and the associated unital completely positive map $\beta_k\colon C(SU_q(N)) \to C(SU_q(N))$ by $\beta_k(x):= ( h_k \ot \id)\Delta(x)$. The map $\beta_k$ is referred to as the $k^{\T{th}}$ \emph{quantum Berezin transform}.
\end{dfn}

For a justification of the chosen terminology, we refer to the discussion after Remark 3.3 in \cite{AKK:Podcon}.
Note that the quantum Berezin transform $\beta_k$ maps $\C O(SU_q(N))$ into $\C O(SU_q(N))$. It was established in \cite[Lemma 4.6]{KaadMikkelsen2023} that $\beta_k$ has finite dimensional image. We now show that the image of $\beta_k$ is in fact contained in a concrete finite dimensional subspace of the coordinate algebra for quantum projective space. We refer to \eqref{eq:defbasismono} and Proposition \ref{p:basismono} for more details on the elements $\om(I,J,m) \in \C O(S_q^{2\ell + 1})$ appearing in the statement below. Notice, in particular, that the index sets $I$ and $J$ belong to $\B N_0^\ell$ and that $m$ belongs to $\B Z$.

\begin{proposition}\label{p:berezinimage}
  Let $k \in \B N_0$. The image of the $k^{\T{th}}$ quantum Berezin transform is contained in the span of the set
  \[
\big\{ \om(I,J,m) \mid {|I|, |J| \leq k} \, \, \T{ and } \, \, \, |I| + m = |J| \big\} .
\]
In particular, it holds that the image of $\be_k$ is finite dimensional and contained in $\C O(\B CP_q^\ell)$. 
\end{proposition}
\begin{proof}
  Consider the modular automorphism $\te \colon \C O(SU_q(N)) \to \C O(SU_q(N))$ for the Haar state $h \colon \C O(SU_q(N)) \to \B C$ so that $h(xy) = h(y \cd \te(x))$ for all $x,y \in \C O(SU_q(N))$. It is well known that $\te(u_{ij}) = q^{2(i + j -N-1)} u_{ij}$ for all $i,j \in \{1,\ldots,N\}$, see e.g. \cite[Proposition 2.5]{MikkelsenKaad2023-Haar}, and we therefore have that $\theta( (z_N^*)^k) = (z_N^*)^k \cd q^{-2k \ell}$. Let $x \in \C O(SU_q(N))$ and put $C_k:=\frac{1}{h((z_N^*)^kz_N^k)}$. Recall now from \cite[Lemma 1.4]{Com:ACQG} that the Haar state is \emph{strongly right invariant} in the sense that 
    \[
(h \ot S)\big( (x \ot 1) \cd \De(y) \big) = (h \ot \id)\big( \De(x) \cd (y \ot 1) \big) \q \T{for all } x,y \in \C O(SU_q(N)) .
    \]
 An application of this property shows that
  \begin{equation}\label{eq:strongrightberezin}
  \begin{split}
  \be_k(x) & = (h_k \ot \id)\De(x) = C_k \cd h\big( (z_N^*)^k x_{(1)} z_N^k\big) \cd x_{(2)} \\
  & = C_k \cd q^{-2k\ell} \cd h\big( x_{(1)} z_N^k (z_N^*)^k  \big) \cd x_{(2)} \\
  & = C_k \cd q^{-2k\ell} \cd (h \ot \id) \big( \De(x) \cd (z_N^k (z_N^*)^k \ot 1) \big) \\
  & = C_k \cd q^{-2k\ell} \cd (h \ot S)\big( (x \ot 1) \cd \De( z_N^k (z_N^*)^k) \big) .
  \end{split}
  \end{equation}
  Using that $\De(z_N) = \De(u_{NN}) = \sum_{j=1}^N u_{Nj} \ot u_{jN}$ we obtain from the computation in \eqref{eq:strongrightberezin} that $\be_k(x)$ belongs to the linear span of all elements of the form
  \[
  S\big( u_{j_1 N} \clc u_{j_k N} \cd (u_{i_1 N})^* \clc (u_{i_k N})^*  \big)
  \]
  where the indices $j_1,\ldots,j_k$ and $i_1,\ldots,i_k$ belong to the finite set $\{1,\ldots,N\}$. However, since both $u = (u_{ij})$ and $v = (v_{ij}) = \big( (-q)^{i-j} u_{ij}^*\big)$ are corepresentation unitaries (the latter by Lemma \ref{l:veecorep}), we get that $S(u_{ij}) = u_{ji}^*$ and $S(u_{ij}^*) = (-q)^{2(j-i)}u_{ji}$. This entails that
  \[
  \begin{split}
  & S\big( u_{j_1 N} \clc u_{j_k N} \cd (u_{i_1 N})^* \clc (u_{i_k N})^*  \big) \\
  & \q = S\big(  (u_{i_k N})^* \big) \clc S\big( (u_{i_1 N})^* \big) \cd S(u_{j_k N}) \clc S(u_{j_1 N}) \\
  & \q = (-q)^{2(N-i_k) \plp 2(N - i_1)} u_{Ni_k} \clc u_{N i_1} \cd u_{Nj_k}^* \clc u_{Nj_1}^*
  \end{split}
  \]
  We may thus conclude that $\be_k(x)$ is contained in the linear span of all elements of the form
  \[
z_{i_k} \clc z_{i_1} \cd z_{j_k}^* \clc z_{j_1}^*
\]
An application of the relations in Proposition \ref{p:identifyquantumsphere} now ends the proof of the present proposition.
\end{proof}

In the rest of the present section, we view $\beta_k$ as a unital completely positive map from $C(\B CP_q^\ell)$ to itself or, alternatively, as a map at the Hopf algebraic level from $\C O(\B CP_q^{\ell})$ to itself.

Remark that whenever $\varphi$ and $\psi \colon \C O(SU_q(N)) \to \B C$ are linear maps we obtain that the corresponding ``left'' and ``right'' slice maps commute with one another, in the sense that
\begin{equation}\label{eq:slicecommute}
\big( (\id \ot \varphi) \De\big)\big( (\psi \ot \id)\De \big)(x)  = \big( (\psi \ot \id) \De\big)\big( (\id \ot \varphi)\De \big)(x)
\end{equation}
for all $x \in \C O(SU_q(N))$.

Notice also that we obtain from Proposition \ref{p:sphereinU} and Proposition \ref{p:identifyquantumsphere} that the right action $\de$ of $\C U_q(\G{u}(N))$ on $\C O(U_q(N))$ induces a right action $\de$ of $\C U_q(\G{u}(N))$ on $\C O(\B CP_q^\ell)$. We pause to clarify a detail regarding this right action: 

\begin{lemma}\label{l:clarifycoact}
  For every $\eta \in \C U_q(\G{u}(N))$ there exists a linear map $\varphi_\eta \colon \C O(SU_q(N)) \to \B C$ such that
  \begin{equation}\label{eq:clarifycoact}
\de_\eta(x) = (\id \ot \varphi_\eta)\De(x) \q \mbox{for all } x \in \C O(\B CP_q^\ell),
\end{equation}
where the coproduct appearing is the coproduct on $\C O(SU_q(N))$.
\end{lemma}
\begin{proof}
  For $\xi \in \C U_q(\G{su}(N))$ and $\eta := \io(\xi) \in \C U_q(\G{u}(N))$, it follows from the compatibility between the pairings in Theorem \ref{t:dualpair} that we may choose $\varphi_\xi := \inn{S^{-1}(\xi),-}$. Since the statement of the lemma is moreover compatible with the algebra structure on $\C U_q(\G{u}(N))$, in the sense that a product $\eta \cd \ze$ on the left hand side of \eqref{eq:clarifycoact} corresponds to the functional $(\varphi_\ze \ot \varphi_\eta)\De$ on the right hand side, it suffices to verify the claim of the lemma for the generators $K_N$ and $K_N^{-1}$ in $\C U_q(\G{u}(N))$. However, for these concrete elements we may apply the unital algebra homomorphisms $\varphi_{K_N}$ and $\varphi_{K_N^{-1}} \colon \C O(SU_q(N)) \to \B C$ determined by the rules
  \[
  \varphi_{K_N}(u_{ij})
  := \fork{ccc}{ q^{-\frac{1}{2N} } \de_{ij} & \T{for} & i \neq N \\ q^{\frac{N-1}{2N}} \de_{ij} & \T{for} & i = N}
  \, \, \T{ and } \, \, \,
  \varphi_{K_N^{-1}}(u_{ij})
  := \fork{ccc}{ q^{\frac{1}{2N} } \de_{ij} & \T{for} & i \neq N \\ q^{\frac{1-N}{2N}} \de_{ij} & \T{for} & i = N} .
  \]
  Remark in this respect that $\varphi_{K_N}(w^*) = \varphi_{K_N^{-1}}(w)^*$ for all $w \in \C O(SU_q(N))$ and that we have the identities
  \[
  (\id \ot \varphi_{K_N}) \De(z_r) = \de_{K_N}(z_r) \cd q^{-\frac{1}{2N}} \, \, \T{ and } \, \, \,
  (\id \ot \varphi_{K_N}) \De(z_r^*) = \de_{K_N}(z_r^*) \cd q^{\frac{1}{2N}}
  \]
  for all $r \in \{1,\ldots,N\}$. Indeed, it then follows that
  \[
(\id \ot \varphi_{K_N}) \De(z_s z_r^*) = \de_{K_N}(z_s z_r^*) \q \T{for all } r,s \in \{1,\ldots,N\} . \qedhere
  \]
\end{proof}

With the results from Section \ref{s:conjugation}, in particular Theorem \ref{t:conjrightcommu} and Theorem \ref{thm:conj-in-terms-of-right-action}, at our disposal, we are now able to show that the quantum Berezin transform is compatible with our Lip-norm $L_q \colon \C O(\B CP_q^\ell) \to \C O(\B CP_q^\ell)$.

\begin{proposition}\label{prop:berezin-contraction}
Let $k\in \B N_0$. The quantum Berezin transform $\beta_k\colon \C O(\B CP_q^\ell) \to \C O(\B CP_q^\ell)$ is a contraction for the Lip-norm $L_q$. 
\end{proposition}
\begin{proof}
We first remark that it follows from \eqref{eq:slicecommute} and Lemma \ref{l:clarifycoact} that $\delta_\eta$ commutes with $\beta_k$ for all $\eta \in \C U_q(\G{u}(N))$.
%
The claim is now a consequence of Theorem \ref{t:conjrightcommu} and Theorem \ref{thm:conj-in-terms-of-right-action}. Indeed, by definition of the Dirac element, Definition \ref{d:diracdef}, we have that the map $\delta_D \colon \C O (\B CP_q^\ell) \to \B M_N\big(\C O (\B CP_q^\ell) \big)$ has the form $\delta_D = (\delta_{D_{ij}})$ with $D_{ij}\in \C U_q(\G{u}(N))$ for all $i,j \in \{1,\ldots,N\}$. Indeed, for every $x \in \C O(\B CP_q^\ell)$ we obtain the desired estimate:
\[
L_q(\beta_k(x)) =  \|\de_D(\beta_k(x))\|
 =  \big\|\B M_N(\beta_k)\big(\delta_D(x)\big)\big\| \\ 
 \leq \|\de_D(x)\| =L_q(x) . 
\]
Here, $\B M_N(\beta_k) \colon \B M_N\big(C(\B CP_q^\ell)\big) \to \B M_N\big( C(\B CP_q^\ell) \big)$ denotes the amplification of $\beta_k$ to matrices of size $N$, and in the inequality we are using that $\beta_k$ is a unital completely positive map.
\end{proof}

Considering the coaction $\De \colon \C O(\B CP_q^\ell) \to \C O(\B CP_q^\ell) \ot \C O(SU_q(N))$ (and its $C^*$-algebraic analogue) the next lemma entails that our seminorm $L_q$ is invariant in the sense of \cite[Definition 8.8]{Li:ECQ}. 

\begin{lemma}\label{lem:invariance-of-Lip}
For every $\varphi\in C(SU_q(N))^*$ and $x\in \C O(\B CP_q^\ell)$ it holds that
\begin{equation}\label{eq:invariance}
L_q\big((\id\ot \varphi)\Delta(x)\big)\leq \|\varphi\|\cdot L_q(x).
\end{equation}
\end{lemma}
\begin{proof}
  Let $\varphi \colon  C(SU_q(N)) \to \B C$ be a fixed linear norm-contraction and record that the amplification of the slice-map
\[
\B M_n( (\id \ot \varphi) \De) \colon \B M_n\big( C(SU_q(N))\big) \to \B M_n\big(C(SU_q(N))\big)
\]
is automatically a linear norm-contraction for all $n \in \B N$ (so that the slice-map is completely contractive). Remark next that it follows from \eqref{eq:slicecommute} that the slice-map $(\id \ot \varphi) \De$ commutes with $\pa_\xi$ for all $\xi \in \C U_q(\G{su}(N))$.
%
%

The claim of the present lemma is now a consequence of Lemma \ref{lem:Lip-norm-in-matrices} by noting that the map $d \colon \C O(\B CP_q^\ell) \to \B M_N(\C O(SU_q(N)))$ has the form $d = (\pa_{\xi_{ij}})_{i,j = 1}^N$ with $\xi_{ij}\in \C U_q(\G{su}(N))$ for all $i,j \in \{1,\ldots,N\}$. Indeed, for every $x \in \C O(\B CP_q^\ell)$ we obtain that
\[
L_q\big((\id\ot \varphi)\Delta(x)\big) = \big\|d((\id \ot \varphi)\Delta(x))\big\| 
 =  \big\|\B M_N( (\id\ot \varphi) \Delta ) d(x)\big\| \leq L_q(x) . \qedhere
\]
\end{proof}

The following result is a variation over \cite[Proposition 4.7]{KaadMikkelsen2023}, adapted to the seminorm $L_q \colon \C O(\B CP_q^\ell) \to \B C$ and restricted to the algebraic setting where the argument becomes simpler. Similar estimates appear in many places throughout the literature on compact quantum metric spaces, see e.g. \cite[Theorem 3.4]{Rie:MSG}, \cite[Lemma 8.7]{Li:ECQ}, \cite[Proposition 6.8]{Leimbach:PWT}, \cite[Proposition 14]{walter-estrada-cp-grps}, \cite[Proposition 4.3]{AKK:Podcon}. {Recall from Section \ref{s:CQMS} that the notation $d_{L_q}$ refers to the Monge-Kantorovich metric associated to the Lip-norm $L_q \colon \C O(\B CP_q^\ell) \to [0,\infty)$.} 

\begin{proposition}\label{prop:berezin-approximation}
For every $x\in \C O(\B CP_q^\ell)$ it holds that $\|\beta_k(x)-x\|\leq d_{L_q}(\epsilon, h_k)\cdot L_q(x)$.
\end{proposition}
\begin{proof}
Let $x \in \C O(\B CP_q^\ell)$ and choose a norm-contraction $\varphi \colon C(SU_q(N))\to \B C$ such that $\big|\varphi( \be_k(x) - x)\big| = \| \be_k(x) - x \|$. An application of Lemma \ref{lem:invariance-of-Lip} now entails the result of the present lemma via the estimates:
  \[
\begin{split}
\big|\varphi(\beta_k(x)-x)\big| 
 =\big|((h_k-\epsilon) \ot \varphi)\Delta(x)\big| 
& \leq {d_{L_q}(h_k,\epsilon)}\cdot L_q\big((\id\ot \varphi)\Delta(x) \big) \\
& \leq {d_{L_q}(h_k,\epsilon)} \cdot L_q(x). \qedhere 
\end{split}
\]
\end{proof}

\section{The quantised interval}\label{s:quantised}
Throughout this section we fix the natural number $N \geq 2$ and put $\ell := N-1$. We furthermore fix the deformation parameter $q\in (0,1]$ and consider the positive element
\[
A := \sum_{i=1}^\ell z_iz_i^* \in C(\B CP_q^\ell) .
\]
The spectrum of $A$ can be computed and it agrees with the subset
\[
I_q := \fork{ccc}{ \{q^{2k} \mid k\in \B N_0\}\cup\{0\} & \T{for} & q \in (0,1)  \\
  \, [0,1]  & \T{for} & q = 1 } 
\]
of the complex plane, see \cite[Lemma 4.2]{HongSzymanski2002} and \cite[Proposition 2.11]{MikkelsenKaad2023-Haar}. We denote the unital $*$-subalgebra generated by $A$ by $\B C[A,1] \su \C O(\B CP_q^\ell)$ and the corresponding unital $C^*$-subalgebra by $C^*(A,1) \su C(\B CP_q^\ell)$. Record that the functional calculus provides a $*$-isomorphism $\iota_q\colon C(I_q) \to C^*(A,1)$ given by $\iota_q(f)=f(A)$ which maps the unital $*$-subalgebra $\C O(I_q) \su C(I_q)$ generated by the inclusion $t \colon I_q \to \B C$ onto $\B C[A,1]$.

In this section we analyse the restriction of our Lip-norm $L_q$ to the unital $*$-subalgebra $\B C[A,1] \su \C O(\B CP_q^\ell)$. This restriction already played an important role in \cite{KaadMikkelsen2023}. To this end, we first introduce a metric $\rho_q$ on $I_q$ which metrises the subspace topology on $I_q \su \B C$. Applying the notation 
\[
L_{\rho_q} \colon \C O(I_q) \to [0,\infty) \q L_{\rho_q}(f) := \sup\Big\{\frac{|f(x)-f(y)|}{\rho_q(x,y)}\mid x,y\in I_q \, , \, \, x \neq y\Big\}
  \]
  for the associated Lipschitz constant seminorm, we then prove the following theorem:

\begin{theorem}\label{t:quantised}
  The restricted Lip-norm $L_q \colon \B C[A,1] \to [0,\infty)$ comes from the metric $\rho_q$ in the sense that
    \begin{equation}\label{eq:quantised}
L_q( \io_q(f) ) =  q \cd \big\| \Na( \io_q(f)) \big\| = L_{\rho_q}(f) \q \mbox{for all } f \in \B C[A,1] .
\end{equation}
\end{theorem}

To ease the notation, for every $n \in \B Z$ we define the $q$-integer
\[
[n]_q := \fork{ccc}{ (q^n - q^{-n})/(q - q^{-1}) & \T{for} & q \in (0,1) \\ n & \T{for} & q = 1} .
\]

For $q = 1$, the metric $\rho_1$ on $I_1 = [0,1]$ is defined by putting
\[
\rho_1(x,y) := \big|\arcsin(2x-1)-\arcsin (2y - 1) \big|,
\]
where $\arcsin\colon [-1,1]\to [-\pi/2, \pi/2 ]$ denotes the principal branch of the inverse of the sine function. This metric clearly metrises the topology of the closed unit interval $[0,1] \su \B C$.

For $q \in (0,1)$, the metric $\rho_q$ on the quantised interval $I_q \su [0,1]$ was originally introduced in \cite{GKK:QI}. For every $n \in \B N_0$, the distance $\rho_q(0, q^{2n})$ is defined as the limit of a convergent series:
\[
\rho_q(0,q^{2n}) := (1 - q^2) \sum_{k=n}^\infty \frac{ q^k}{ \sqrt{1 - q^{2(k+1)}}}
\]
and for every $n,m \in \B N_0$, we define
\[
\rho_q( q^{2n}, q^{2m}) := \big| \rho_q(0, q^{2n}) - \rho_q(0, q^{2m}) \big| .
\]
In particular, we have the formula
\[
\rho_q( q^{2n}, q^{2(n+1)}) = (1 - q^2) \cd \frac{ q^n}{ \sqrt{1 - q^{2(n+1)}}} \q \T{for all } n \in \B N_0 .
\]
It is not difficult to see that the metric $\rho_q$ metrises the topology of the quantised interval. Moreover, as shown in \cite[Lemma 3.5]{GKK:QI}, the Lipschitz constant of a function $f\in \C O(I_q)$ can be computed by comparing neighbouring points:
\begin{equation}\label{eq:Lipschitz-constant-formula}
L_{\rho_q}(f)= \sup\Big\{ \frac{|f(q^{2k})-f(q^{2(k+1)})|}{\rho_q(q^{2k}, q^{2(k+1)})} \mid k \in \B N_0\Big\} .
\end{equation}

The following result is a consequence of \cite[Lemma 5.3 and Proposition 5.8]{KaadMikkelsen2023}. Remark in this respect that the proof of \cite[Proposition 5.8]{KaadMikkelsen2023} carries over verbatim to cover the case of $q = 1$ as well, and that the statement of \cite[Lemma 5.3]{KaadMikkelsen2023} is obvious for $q = 1$. 

\begin{lemma}\label{l:quantisedI}
  We have the identities
  \begin{equation}\label{eq:quantisedI}
\Na(A) \cd A = q^{-2}  A \cd  \Na(A) \, \, \mbox{ and } \, \, \, q^2 \cd \Na(A)^* \Na(A) = A (1 - q^2 A) .
  \end{equation}
\end{lemma}
%
Let us introduce the positive element $G :=  A^{1/2} (1 - q^2 A)^{1/2} \in C^*(A,1)$ and notice that Lemma \ref{l:quantisedI} entails the identity
\begin{equation}\label{eq:nabla*nabla}
q^2 \cd \Na(A)^* \Na(A) = G^2 .
\end{equation}
Next, define the linear map $\T{Der}_q \colon \B C[A,1] \to \B C[A,1]$ by putting
\[
\T{Der}_q(A^n) := \fork{ccc}{ q^{n-1} [n]_q \cd A^{n-1} & \T{for} & n \geq 1 \\ 0 & \T{for} & n = 0} .
\]

\begin{proposition}\label{p:quantisedII}
  Let $x \in \B C[A,1]$. We have the identities
  \begin{equation}\label{eq:quantisedII}
\Na(x) = \Na(A) \cd \T{Der}_q(x) \, \,  \mbox{ and }  \, \, \, q \cd \| \Na(x) \| = \| G \cd \T{Der}_q(x) \| . 
\end{equation}
\end{proposition}
\begin{proof}
The first identity in \eqref{eq:quantisedII} follows from an induction argument based on the first identity in \eqref{eq:quantisedI} and the Leibniz rule for $\Na$. The second identity is then an immediate consequence of the first identity in \eqref{eq:quantisedII} and the identity in \eqref{eq:nabla*nabla}. 
\end{proof}

Let us from now on suppress the isomorphism $\io_q \colon C(I_q) \to C^*(A,1)$.
%

\begin{lemma}\label{l:quantisedIII}
  Suppose that $q$ belongs to $(0,1)$. We have the identity
  \begin{equation}\label{eq:metricide}
  \big( G \cd \T{Der}_q( f ) \big)(q^{2k}) = \frac{f(q^{2k}) - f(q^{2(k+1)}) }{ \rho_q(q^{2k}, q^{2(k+1)}) }
  \end{equation}
  for all $k \in \B N_0$ and all $f \in \C O(I_q)$.
\end{lemma}
\begin{proof}
  It suffices to prove the identity in the case where $f = A^n$ for some $n \in \B N$ (for $f = 1$ both sides of \eqref{eq:metricide} are equal to zero). In this situation, the relevant identity follows from the computation
  \[
  \begin{split}
  & \big( G \cd \T{Der}_q( f ) \big)(q^{2k})
  = q^k \cd \sqrt{ 1 - q^{2(k+1)}} \cd \frac{1 - q^{2n}}{1 - q^2} \cd q^{2k(n-1)} \\
  & \q = \frac{1}{\rho_q(q^{2k}, q^{2(k+1)})} \cd ( q^{2k n} - q^{2(k+1) n} ) 
  = \frac{A^n(q^{2k}) - A^n(q^{2(k+1)})}{\rho_q(q^{2k}, q^{2(k+1)})} . \qedhere
  \end{split}
  \]
\end{proof}

\begin{proof}[Proof of Theorem \ref{t:quantised}]
  Let $f \in \C O(I_q)$. 
   To begin with, remark that the first identity in \eqref{eq:quantised} follows from the second identity in \eqref{eq:quantisedII}. Indeed, for every $x \in \B C[A,1]$ we have that $\| G \cd \T{Der}_q(x) \| = \| G \cd \T{Der}_q(x^*) \|$.
Suppose now that $q \in (0,1)$. It follows from Proposition \ref{p:quantisedII}, Lemma \ref{l:quantisedIII} and the identity in \eqref{eq:Lipschitz-constant-formula} that
  \[
  \begin{split}
  q \cd \| \Na( f ) \| & = \sup_{k \in \B N_0} | G(q^{2k}) \cd \T{Der}_q(f) (q^{2k}) | \\
  & = \sup_{k \in \B N_0} \frac{\big| f(q^{2k}) - f(q^{2(k+1)}) \big|}{ \rho_q(q^{2k}, q^{2(k+1)}) } 
  =  L_{\rho_q}( f) .
  \end{split}
  \]
Suppose next that $q = 1$. We equip $[-\pi/2,\pi/2]$ with the standard metric and recall that the Lipschitz constant seminorm of a smooth function $g \colon [-\pi/2,\pi/2] \to \B C$ agrees with the supremum norm of the derivative $g' \colon [-\pi/2,\pi/2] \to \B C$. Hence, considering the isometry $\phi \colon [-\pi/2,\pi/2] \to [0,1]$ given by $\phi(r) := \frac{1}{2}( \sin(r) + 1)$, we only need to show that
  \begin{equation}\label{eq:nablalipschitz}
\| \Na(f) \| = \| ( f \ci \phi)' \| .
\end{equation}
However, for every $r \in [-\pi/2,\pi/2]$ we have that
\[
( f \ci \phi)'(r) = \frac{1}{2} \cos(r) \cd f'(\phi(r)) = \sqrt{ \phi(r) \cd (1 - \phi(r)) } \cd f'( \phi(r)) = (G \cd f')( \phi(r)) .
\]
The identity in \eqref{eq:nablalipschitz} therefore follows from Proposition \ref{p:quantisedII}.
\end{proof}

%

\subsection{Restricting the states}
Consider the surjective homomorphism of Hopf $*$-algebras $\Phi \colon \C O(SU_q(N)) \to \C O(SU_q(\ell))$ defined on the generators by
\[
\Phi(u_{ij}) := \fork{ccc}{ 
			u_{ij} & \T{for} & 1\leq i,j\leq \ell \\
            \delta_{ij} & \T{for} & i = N \T{ or } j = N } .
\]
Letting $h \colon \C O(SU_q(\ell)) \to \B C$ denote the Haar state we obtain a conditional expectation at the Hopf-algebraic level
\[
E_\Phi =(\id \ot h \Phi)\Delta \colon \C O(SU_q(N)) \to \C O(SU_q(N)) .
\]
We apply the same notation for the $C^*$-algebraic version of $E_\Phi$ which is a conditional expectation from $C(SU_q(N))$ to $C(SU_q(N))$ (the image is considerably smaller than $C(SU_q(N))$).

In this subsection, we shall see that $E_\Phi$ can be applied to show that the Monge-Kantorovich distance between the states $h_k$ from Definition \ref{d:berezinstates} and the counit $\epsilon$ can be computed from their corresponding restrictions to the continuous functions on the quantised interval $C^*(A,1) \cong C(I_q)$. This is a considerable advantage for us since we know exactly what the relevant metric on the quantised interval $I_q$ looks like, see Theorem \ref{t:quantised}.



\begin{lemma}\label{lem:states-inv-under-E}
The conditional expectation $E_\Phi$ maps $\C O(\B CP_q^\ell)$ onto $\B C[A,1]$ and for every $x \in C(\B CP^\ell_q)$ it holds that 
\begin{equation}\label{eq:invarianceunderE}
\epsilon(E_\Phi(x)) = \epsilon(x) \, \, \  \mbox{ and } \ \, \, \, h_k(x) = h_k(E_\Phi(x)) \q \mbox{for all } k \in \B N_0 .
\end{equation}
Moreover, the sequence of states $\{ h_k \}_{k\in \B N_0}$ converges to the restricted counit $\epsilon|_{C(\B CP^\ell_q)} \colon C(\B CP_q^\ell) \to \B C$ in the weak$^*$-topology on $\C S\big(C(\B CP_q^\ell)\big)$.
\end{lemma}
\begin{proof}
  The statement regarding the image $E_\Phi\big( \C O(\B CP_q^\ell) \big)$ follows from the considerations in the proofs of \cite[Proposition 3.1 and Theorem 3.3]{Nagy1993}. For $q\in (0,1)$, the remaining results were proved in \cite{KaadMikkelsen2023}. More precisely, \cite[Lemma 4.2]{KaadMikkelsen2023} shows the invariance of the states under $E_\Phi$ and \cite[Proposition 4.3]{KaadMikkelsen2023} establishes the weak$^*$ convergence statements. The result regarding invariance of the states under $E_\Phi$ carries over to the case $q=1$ without any changes to the proof, and the present proof is therefore complete if we can establish the relevant weak$^*$-convergence result for $q = 1$.

Suppose thus that $q = 1$. We need to show that the sequence of states $\{h_k\}_{k\in \B N_0}$ converges to the restricted counit. However, because of the identities in \eqref{eq:invarianceunderE} and since the image of $E_\Phi \colon C( \B CP^\ell_1) \to C(\B CP^\ell_1)$ agrees with $C^*(A,1) = C^*(z_Nz_N^*,1)$ we only need to fix an $m \in \B N$ and establish that $\lim_{k \to \infty} h_k\big( z_N^m (z_N^m)^* \big) = 1$. Now, for every $n \in \B N$ we have the identity $h( A^n ) = \tfrac{\ell}{\ell + n}$. This can for instance be derived from the corresponding computation in \cite[Lemma 3.2]{MikkelsenKaad2023-Haar} for $q<1$ together with the continuity of the field of Haar states \cite[Theorem 3.17]{Nagy2000}. A straightforward computation now shows that
\[
h\big( (z_N z_N^*)^n \big) = h\big( (1 - A)^n \big) = 1/ {\ell + n \choose \ell}  .
\]
We therefore obtain the desired limit computation as follows:
\[
\begin{split}
  \lim_{k \to \infty} h_k\big( z_N^m (z_N^m)^* \big)& = \lim_{k\to \infty} h\big(z_N^k(z_N^*)^k\big)^{-1}\cdot h\big(z_N^{k+m}(z_N^*)^{k+m}\big) \\
  & = \lim_{k \to \infty} {\ell + k \choose \ell}/{\ell + k + m \choose \ell} \\
& = \lim_{k \to \infty} \frac{ (k+1) \clc (k+m)}{ (\ell + k + 1) \clc (\ell + k + m)} = 1 . \qedhere
\end{split}
\]
\end{proof}

\begin{lemma}\label{lem:E-Lip-contractive}
The conditional expectation $E_\Phi \colon C(\B CP_q^\ell) \to C(\B CP_q^\ell)$ is a contraction for the Lip-norm $L_q \colon \C O(\B CP_q^\ell) \to [0,\infty)$.
\end{lemma}
\begin{proof}
It follows from \eqref{eq:slicecommute} that $\pa_\eta( E_\Phi(x) ) = E_\Phi( \pa_\eta(x) )$ for all $x \in \C O(\B CP_q^\ell)$. We therefore obtain from Lemma \ref{lem:Lip-norm-in-matrices} that 
\[
L_q\big(E_\Phi(x)\big)= \big\|d(E_\Phi(x))\big\|= \big\|\B M_N(E_\Phi)(d(x))\big\|
\leq \|d(x)\|=L_q(x),
\]
where $\B M_N(E_\Phi)$ denotes the $N\times N$-matrix amplification of $E_\Phi$ which is contractive since $E_\Phi$ is a unital completely positive map. 
\end{proof}

Recall from Proposition \ref{p:quantummetricCPq} and Corollary \ref{cor:cqms-when-q=1} that the pair $\big( \C O(\B CP_q^\ell), L_q \big)$ is a compact quantum metric space. Upon restricting $L_q$ to $\B C[A,1] \su \C O(\B CP_q^\ell)$ we again obtain a compact quantum metric space and an associated metric on the state space $\C S(C^*(A,1))$ which we will also denote by $d_{L_q}$ in the sequel. 

\begin{proposition}\label{prop:dist-the-same-after-restriction}
  For all $k\in \B N_0$, it holds that
  \[
  d_{L_q}\big(h_k,\epsilon|_{C(\B CP_q^\ell)} \big)=d_{L_q}\big(h_k|_{C^*(A,1)}, \epsilon|_{C^*(A,1)} \big) .
  \]
\end{proposition}
\begin{proof}
The inequality $d_{L_q}\big(h_k,\epsilon|_{C(\B CP_q^\ell)} \big) \geq d_{L_q}\big(h_k|_{C^*(A,1)}, \epsilon|_{C^*(A,1)} \big)$ is clear. For the opposite, let $x\in \C O(\B CP_q^\ell)$ with $L_q(x)\leq 1$ be given. By Lemma \ref{lem:states-inv-under-E} and Lemma \ref{lem:E-Lip-contractive}, it follows that $E_\Phi(x)\in \B C[A,1]$ and that $L_q\big(E_\Phi(x) \big)\leq 1$, and one more application of Lemma \ref{lem:states-inv-under-E} therefore ensures that
\[
\big|h_k(x)-\epsilon(x)\big|=\big|h_k(E_\Phi(x))-\epsilon (E_\Phi(x))\big|\leq d_{L_q}\big(h_k|_{C^*(A,1)}, \epsilon|_{C^*(A,1)} \big) .
\]
This shows that $d_{L_q}\big(h_k,\epsilon|_{C(\B CP_q^\ell)} \big) \leq d_{L_q}\big(h_k|_{C^*(A,1)}, \epsilon|_{C^*(A,1)} \big)$.
\end{proof}

The last result in this section, provides a more explicit upper bound on the quantity $d_{L_q}(h_k,\epsilon)$, which will enable us to obtain (in the section to follow) a necessary uniformity in the fuzzy approximation of quantum projective space. This will eventually allow us to prove our main continuity result.  The estimate here below is the direct analogue of the one proven for the Podle{\'s} sphere in \cite[Lemma 4.8]{AKK:Podcon}.

In line with the notation applied in Section \ref{s:quantised}, we let $\iota_q\colon C(I_q)\to C(\B CP_q^\ell)$ denote the injective unital $*$-homomorphism given by $\io_q(f) := f(A)$. Remark that it follows from Theorem \ref{t:quantised} that $\iota_q$ induces an isometric unital $*$-isomorphism $\io_q \colon \C O(I_q) \to \B C[A,1]$, where the adjective ``isometric'' means that $L_q(f(A)) = L_{\rho_q}(f)$ for all $f \in \C O(I_q)$. 

\begin{lemma}\label{lem:upper-bound-on-dist-to-counit}
  For all $k \in \B N_0$, we have the inequality
  \[
  d_{L_q}\big(h_k, \epsilon|_{C(\B CP_q^\ell)} \big) \leq {\frac{1}{h\big((z_N^*)^k \cd z_N^k\big)}}
  \cdot h\big((z_N^*)^k \cdot  \iota_q(\rho_q(0,-)) \cdot z_N^k\big) .
  \]
\end{lemma}
\begin{proof}
 Notice first that since $\epsilon(A)=0$ we have the identity $\epsilon\big(\iota_q(f) \big) = f(0)$ for all $f\in C(I_q)$. Moreover, from Proposition \ref{prop:dist-the-same-after-restriction} we get that
\[
d_{L_q}\big(h_k,\epsilon|_{C(\B CP_q^\ell)}\big)=d_{L_q}(h_k|_{C^*(A,1)}, \epsilon|_{C^*(A,1)}\big).
\]
Let now $f\in \C O(I_q)$ be given and suppose that $L_q(f(A)) \leq 1$. The result of the lemma is a consequence of the following estimates: 
\[
\begin{split}
  & \big|\epsilon(f(A))- h_k(f(A))\big|
  = \big| (h_k\iota_q)\big(f(0)\cd 1-f\big) \big| \leq (h_k \iota_q)\big(|f(0) \cd 1 - f|\big) \\
& \q \leq (h_k \iota_q) \big(L_{\rho_q}(f) \cdot \rho_q(0,-) \big) = L_q(f(A)) \cdot (h_k \iota_q)\big(\rho_q(0,-)\big) \\
  &\q \leq (h_k \iota_q)\big(\rho_q(0,-)\big)
  = \frac{1}{h\big((z_N^*)^k \cd z_N^k\big)} \cdot h\big((z_N^*)^k \cdot  \iota_q(\rho_q(0,-)) \cdot z_N^k\big) . \qedhere
\end{split}
\]
\end{proof}


\section{Convergence and continuity results}
        In this section, we are finally able to prove our main result,  Theorem \ref{t:qghcont}, establishing continuity in quantum Gromov-Hausdorff distance of the quantum projective spaces. The strategy is to combine the continuous field of $C^*$-algebras introduced in Subsection \ref{ss:Cstarpicture} with the fuzzy approximations to quantum projective space which we are going to obtain here below via the quantum Berezin transform introduced in Section \ref{sec:fuzzy}.

        As usual, let us fix the natural number $N \geq 2$ and put $\ell := N - 1$.
%

\subsection{Fuzzy approximations}
Throughout this subsection the deformation parameter $q \in (0,1]$ is fixed. For every $k \in \B N_0$, define the operator system $F_q^k$ as the image of the quantum Berezin transform $\be_k \colon C(\B CP_q^\ell) \to C(\B CP_q^\ell)$ and recall from Proposition \ref{p:berezinimage} that $F_q^k \su \C O(\B CP_q^\ell)$ is finite dimensional.
As a consequence of Proposition \ref{p:quantummetricCPq} and Corollary \ref{cor:cqms-when-q=1}, we get that the pair $(F_q^k, L_q)$ is a compact quantum metric space and we refer to this pair as a \emph{fuzzy quantum projective space}. This terminology is to some extent justified by the following theorem.

\begin{theorem}\label{thm:fuzzy-approx}
The sequence of finite dimensional compact quantum metric spaces $(F_q^k, L_q)_{k\in \B N_0}$ converges to $(\C O(\B CP_q^\ell), L_q)$ for the quantum Gromov-Hausdorff distance. 
 \end{theorem}
 \begin{proof}
   We know from Lemma \ref{lem:states-inv-under-E} that the sequence of states $\{ h_k\}_{k \in \B N_0}$ converges to the restriced counit $\epsilon|_{C(\B CP_q^\ell)}$ in the weak$^*$ topology. Since $(\C O (\B CP_q^\ell),L_q)$ is a compact quantum metric space, we therefore obtain that the sequence $\{ h_k\}$ converges to $\epsilon|_{C(\B CP_q^\ell)}$ with respect to the Monge-Kantorovich metric $d_{L_q}$ on the state space for $C(\B CP_q^\ell)$. The quantum Gromov-Hausdorff convergence of $(F_q^k, L_q) $ to  $(\C O (\B CP_q^\ell),L_q)$ therefore follows from Proposition \ref{prop:qgh-estimate} via an application of Proposition \ref{prop:berezin-contraction} and Proposition \ref{prop:berezin-approximation}. 
 \end{proof}

 For $k \in \B N_0$ it turns out to be technically convenient to pass from $F_q^k$ itself to a (possibly) larger finite dimensional operator system $X_q^k \su \C O(\B CP_q^\ell)$. We refer to \eqref{eq:defbasismono} for the definition of the vectors $\om(I,J,m)$, for $I,J \in \B N_0^\ell$ and $m \in \B Z$, and define 
\[
X_q^k := \T{span}_{\B C}\big\{ \om(I,J,m) \mid |I|, |J| \leq k \T{ and } |I| + m = |J| \big\} . 
\]
Notice in this respect that the unital subspace $X_q^k \su \C O(\B CP_q^\ell)$ is indeed invariant under the involution since $\om(I,J,m)^*$ agrees with a constant times $\om(J,I,-m)$. 

\begin{lemma}\label{l:qghtoXq}
  We have the inclusion $F_q^k \su X_q^k$ and the dimension of the finite dimensional operator system $X_q^k$ is independent of $q \in (0,1]$. It moreover holds that
  \[
\distq\big( (X_q^k, L_q) ; (\C O(\B CP_q^\ell), L_q) \big) \leq d_{L_q}( h_k, \epsilon|_{C(\B CP_q^\ell)} ) . 
  \]
\end{lemma}
\begin{proof}
The fact that $F_q^k$ is contained in $X_q^k$ was already proved in Proposition \ref{p:berezinimage}. Moreover, it follows from Proposition \ref{p:basismono} that the dimension of $X_q^k$ is given by the number of elements in the set
\[
\big\{ (I,J,m) \in \B N_0^\ell \ti \B N_0^\ell \ti \B Z 
\mid |I|, |J| \leq k \T{ and } |I| + m = |J| \big\} .
\]
The claimed estimate on the quantum Gromov-Hausdorff distance follows from the argument provided in the proof of Theorem \ref{thm:fuzzy-approx}. This argument can indeed be applied since the image of $\be_k \colon C(\B CP_q^\ell) \to C(\B CP_q^\ell)$ is contained in $X_q^k$ and $X_q^k$ is contained in $\C O(\B CP_q^\ell)$. This ends the proof of the lemma. 
\end{proof}

\subsection{Continuity in the deformation parameter}
%
In this subsection, for every $\de > 0$ we work with the continuous field of unital $C^*$-algebras $C(SU_\bullet (N))$ over $[\delta, 1]$ which we discussed in Subsection \ref{ss:Cstarpicture}. 
Most of our notation will be adorned with an additional $q$ or $\bullet$ to indicate if we are working in the field or its fibre over $q$. For example $z_{i,\bullet}$ denotes the element in $C(SU_\bullet(N))$ whose fibre at $q$ agrees with the element $z_i \in C(SU_q(N))$ and the latter will therefore also be denoted $z_{i,q}$ for notational clarity. 

As a first ingredient in the proof of Theorem \ref{t:qghcont}, we need to argue that the approximation of the compact quantum metric space $\big( \C O(\B CP_q^\ell), L_q \big)$ by the finite dimensional compact quantum metric spaces $( X_q^k, L_q)$, ensured by Lemma \ref{l:qghtoXq}, can be obtained in a locally uniform manner. We therefore provide a careful analysis of the upper bound obtained in Lemma \ref{lem:upper-bound-on-dist-to-counit}.

\begin{proposition}\label{prop:Hk-bound}
Let $\de > 0$. The function $H^k\colon [\delta, 1] \to \B C$ defined by
\[
q \longmapsto \frac{1}{h\big((z_{N,q}^*)^k \cd z_{N,q}^k\big)} \cdot h\big((z_{N,q}^*)^k \cdot  \iota_q(\rho_q(0,-)) \cdot (z_{N,q})^k\big) 
\]
 is continuous for every $k \in \B N_0$. Moreover, for each $q\in [\delta,1]$ it holds that $\lim_{k\to \infty} H^k(q)=0$.
\end{proposition}
\begin{proof}
Consider the unital $C^*$-subalgebra $B\subseteq C(SU_\bullet (N))$ generated by $C([\delta, 1])$ and $A_{\bullet}$. Denote by $\xi \in C([\delta,1])$ the generator $\xi(q)=q$. We now combine the spectra of the elements $A_q$ for $q \in [\de,1]$ into a compact subset in $\B R^2$ in the following way:
\[
\Omega :=\big\{(q, t)\in [\delta, 1]\times [0,1]\mid t\in I_q\big\} .
\]
Let us show that $\Omega$ agrees with the Gelfand spectrum of the commutative unital $C^*$-algebra $B$. To this end, note first that for $q \in [\de,1]$ the quotient map $\pi_q \colon C(SU_\bullet(N)) \to C(SU_q(N))$ maps $B$ onto $C^*(A_q,1) \cong C(I_q)$. For each $(q,t)\in \Omega$, we therefore obtain a character $\omega_{(q,t)}$ on $B$ by setting
\[
\omega_{(q,t)}(x):=\ev_t(\pi_q(x)),
\]
where $\ev_t\colon C(I_q)\to \CC$ denotes evaluation at the point $t \in I_q$.  Conversely, for a character $\omega\colon B\to \B C$, we put $q:=\omega(\xi)$ and $t:=\omega(A_\bullet)$ and aim to show that $\omega=\omega_{(q,t)}$. A density and continuity argument entails that $\omega(f) = f(q)$ for all $f\in C([\delta,1])$ and we therefore obtain that $\omega$ vanishes on $B \cap \ker(\pi_q)$. Consequently, our character $\om$ induces a character on $B/ \big( B \cap \ker(\pi_q) \big) \cong C^*(A_q,1)$ and hence $t = \om(A_\bullet)$ belongs to the quantised interval $I_q$. This shows that $\om = \om_{(q,t)}$.
The above argument establishes that the map $(q,t)\mapsto \omega_{(q,t)}$ provides a bijection from $\Omega$ onto the Gelfand spectrum of $B$. It is straightforward to verify that this map is continuous and hence a homeomorphism by compactness.

For every $q \in [\de,1]$, denoting the Gelfand isomorphisms $B\cong C(\Omega)$ and $C^*(A_q,1) \cong C(I_q)$ by $\Ga$ and $\ga_q$, respectively, we obtain a commutative diagram
\[
\xymatrix{
B \ar[rr]^{\pi_q} \ar[d]_{\Gamma} & & C^*(A_q,1) \ar[d]^{\ga_q}\\
C(\Omega) \ar[rr]_{\T{res}_q} & & C(I_q)
}
\]
where $\T{res}_q$ denotes the restriction map coming from the inclusion $I_q \su \Om$ given by $t \mapsto (q,t)$. The commutativity of the diagram is easily verified by inspection on the generators $A_\bullet$ and $\xi$ in $B$.

Remark now that it was proved in \cite[Lemma 4.10]{AKK:Podcon} that the map $g \colon \Omega \to [0,\infty)$ given by $g(q,t)=\rho_q(0,t)$ is continuous. We may thus define the element $y_\bullet:=\Gamma^{-1}(g)\in B$ and by commutativity of the diagram above, we have the identity
\[
 y_q=\iota_q(\rho_q(0,-)) \q \T{for all } q \in [\de,1] .
\]
For $k \in \B N_0$, the claimed continuity of the function $H^k$ now follows since both $(z_{N,\bullet}^*)^k \cdot  z_{N,\bullet}^k$  and $(z_{N,\bullet}^*)^k \cdot  y_\bullet \cdot z_{N,\bullet}^k$ are in $C(SU_\bullet(N))$. Indeed, these inclusions entail the continuity statement since the Haar states on the fibres $C(SU_q(N))$ for $q \in [\de,1]$ can be gathered into a continuous field of faithful states by \cite[Theorem 1.1]{Nagy1993} and \cite[Theorem 3.17]{Nagy2000} (see also \cite[Proposition 7.1]{Bla:DCH} for the case where $N=2$).  

For the convergence statement, let $q \in [\de,1]$ and note that $H^k(q) = h_k(y_q)$ for all $k \in \B N_0$. An application of Lemma \ref{lem:states-inv-under-E} yields that the sequence $\{ H^k(q) \}_{k \in \B N_0}$ converges to $\epsilon(y_q)$. However, since the counit on $C^*(A_q,1)$ is given by evaluation at $0 \in I_q$ we get that $\epsilon(y_q) = \rho_q(0,0) = 0$ so that the sequence $\{ H^k(q) \}_{k \in \B N_0}$ does indeed converge to zero. 
\end{proof}

\begin{proposition}\label{prop:uniform-fuzzy-approx}
For every $q_0\in (0,1]$ and every $\varps>0$ there exist a $k\in \B N_0$ and an open neighbourhood $\C N \su (0,1]$ of $q_0$ such that we have the estimate
\[
\distq\big((\C O(\B CP_q^\ell),L_q); (X_q^k, L_q)\big)<\varps \q \mbox{for all } q \in \C N.
\]
\end{proposition}
\begin{proof}
Given $q_0\in (0,1]$ and $\varps>0$ we find, via Proposition \ref{prop:Hk-bound}, a $k\in \B N_0$ such that $H^k(q_0)<\varps$. From the continuity statement in Proposition \ref{prop:Hk-bound}, we therefore obtain an open neighbourhood $\C N \su (0,1]$ of $q_0$ such that $H^k(q)< \varps$ for all $q\in \C N$. The claimed inequality now follows from Lemma \ref{lem:upper-bound-on-dist-to-counit} and Lemma \ref{l:qghtoXq}. 
\end{proof}

As a second ingredient, for fixed $k \in \B N_0$ we will need that the fuzzy approximations $(X_q^k,L_q)$ vary continuously in the quantum Gromov-Hausdorff distance with respect to the deformation parameter $q$.

%

\begin{lemma}\label{lem:fuzzy-cont}
For each $k\in \B N_0$ and each $\delta>0$, the family of compact quantum metric spaces $(X_q^k, L_q)_{q\in [\delta,1]}$ depends continuously on $q$ with respect to Rieffel's quantum Gromov-Hausdorff distance. 
\end{lemma}
\begin{proof}
Let $k \in \B N_0$ and $\de > 0$ be given. 
We wish to apply \cite[Theorem 11.2]{Rie:GHD} and will therefore pass to the order unit setting. To this end, for $I,J \in \B N_0^\ell$ and $m \in \B Z$, introduce the vector
\[
\om_\bullet(I,J,m) := z_{N,\bullet}^{i_1} (z_{N,\bullet}^*)^{j_1} \clc (z_{2,\bullet})^{i_\ell} (z_{N,\bullet}^*)^{j_\ell} z_{1,\bullet}^m
\]
inside the continuous field of $C^*$-algebras $C(SU_\bullet(N))$ over $[\de,1]$, where we again apply the convention $z_{1,\bullet}^m := (z_{1,\bullet}^*)^{-m}$ for $m < 0$. 
Define the finite dimensional operator subsystem
\[
X^k_\bullet := \T{span}_{\B C}\big\{ \om_\bullet(I,J,m) \mid |I|, |J| \leq k \T{ and } |I| + m = |J| \big\} \su C(SU_\bullet(N))
\]
as well as the associated order unit space $V^k_\bullet := (X^k_\bullet)_{\sa}$. Note that the fibre map $\pi_q\colon C(SU_\bullet(N)) \to C(SU_q(N))$ sends $V^k_\bullet$ bijectively onto $V^k_q:=(X^k_q)_{\sa}$ for every $q \in [\de,1]$. Indeed, it follows by definition that $\pi_q \colon V^k_\bullet \to V^k_q$ is surjective and injectivity follows from Proposition \ref{p:basismono} via the inequality
\[
\T{dim}_{\B R}(V^k_\bullet) = \T{dim}_{\B C}(X^k_\bullet) \leq \T{dim}_{\B C}(X^k_q) = \T{dim}_{\B R}(V^k_q). 
\]
For each $q\in [\delta,1]$, the space $V^k_\bullet$ acquires an order unit space structure from $V^k_q$ via the isomorphism of real vector spaces $\pi_q \colon V^k_\bullet \to V^k_q$. We denote the corresponding order unit norm on $V^k_\bullet$ by $\| \cd \|_q \colon V^k_\bullet \to [0,\infty)$. For a vector $x \in V^k_\bullet$, the norm $\| x \|_q$ does of course agree with the $C^*$-norm of $\pi_q(x) \in C(SU_q(N))$. Lastly, we equip $V^k_\bullet$ with a Lip-norm $\tilde{L}_q \colon V^k_\bullet \to [0,\infty)$ defined by $\tilde{L}_q(x) := L_q( \pi_q(x))$. Notice in this respect that the order unit in $V^k_\bullet$ agrees with $1_\bullet$. 

    Since $C(SU_\bullet(N))$ is a continuous field of $C^*$-algebras we immediately obtain that the map $q\mapsto \|x\|_q$ is continuous whenever $x \in V^k_\bullet$ is a fixed vector. Moreover, for each $x \in V^k_\bullet$ it follows from Lemma \ref{l:deltaaction} and the definition of $d$ from \eqref{eq:defleftderiv} (see also \eqref{eq:nabla} and \eqref{eq:nablabar}) that we may find an element $d_\bullet(x) \in \B M_N\big( C(SU_\bullet(N))\big)$ such that $\B M_N(\pi_q)(d_\bullet(x)) = d\big( \pi_q(x) \big)$ for all $q \in [\de,1]$. Since the matrix $C^*$-algebra $\B M_N\big(C(SU_\bullet(N)) \big)$ is also a continuous field of $C^*$-algebras (with fibres $\B M_N\big( C(SU_q(N)) \big)$ for $q \in [\de,1]$) an application of Lemma \ref{lem:Lip-norm-in-matrices} now shows that the map
\[
q \mapsto \tilde{L}_q(x)=  \big\| \B M_N(\pi_q)( d_\bullet(x) ) \big\|
\]
is continuous. The conditions in \cite[Theorem 11.2]{Rie:GHD} are therefore satisfied and we therefore obtain that the order unit compact quantum metric spaces $(V^k_q,L_q)_{q\in [\delta, 1]}$ vary continuously for Rieffel's order unit quantum Gromov-Hausdorff distance. To finish the proof, we recall from Section \ref{sec:qgh-dist} that the quantum Gromov-Hausdorff distance between operator system compact quantum metric spaces from Definition \ref{d:qdist} agrees with Rieffel's original definition from  \cite{Rie:GHD} applied to the order unit spaces that arise by passing to selfadjoint elements. 
\end{proof}

With all of the results above at our disposal, we may now obtain our main theorem via a simple triangle inequality argument.

\begin{theorem}\label{t:qghcont}
The family of compact quantum metric spaces $\big( \C O(\B CP_q^\ell), L_q \big)_{q \in (0,1]}$ varies continuously in the deformation parameter $q$ with respect to the quantum Gromov-Hausdorff distance. 
\end{theorem}
\begin{proof}
We fix a $q_0\in (0,1]$ and an $\varps>0$. By Lemma \ref{prop:uniform-fuzzy-approx}, there exists a $k\in \B N_0$ such that $\distq\big((X_q^k,L_q);  (\C O(\B CP_q^{\ell}), L_q)\big)<\varps/3$ for all $q$ in a suitable open neighbourhood $\C N$ of $q_0 \in (0,1]$. Upon shrinking this neighbourhood $\C N$ if necessary, Lemma \ref{lem:fuzzy-cont} ensures that $\distq\big((X_q^k,L_q); (X_{q_0}^k,L_{q_0})\big)<\varps/3$ for all $q\in \mathcal{N}$, and the triangle inequality for the quantum Gromov-Hausdorff distance, see \cite[Theorem 4.3]{Rie:GHD}, therefore implies that
\[
\distq\big( (\C O(\B CP_q^{\ell}), L_q); (\C O(\B CP_{q_0}^{\ell}), L_{q_0})\big)<\varps \q \T{for all } q \in \C N . \qedhere
\]
\end{proof}

We single out the following  important special case of Theorem \ref{t:qghcont}.

\begin{cor}\label{cor:conv-to-classical}
The compact quantum metric spaces $\big(\C O(\B CP_q^{\ell}), L_q\big)$ converge to $\big(\C O(\B CP^\ell), \tfrac12 \cd L_{\OO{FS}} \big)$ as $q$ tends to $1$ with respect to the quantum Gromov-Hausdorff distance.
\end{cor}
\begin{proof}
As explained in Section \ref{sec:qgh-dist}, $\distq\big((\C O(\B CP_q^{\ell}), L_q);(\C O(\B CP^\ell), \tfrac12 \cd L_{\OO{FS}} ) \big)$ agrees with Rieffel's original definition applied to the associated order unit compact quantum metric spaces of selfadjoint elements. The statement therefore follows from Theorem \ref{t:qghcont} and Corollary  \ref{cor:Lip-norm-identitty-sa}.
\end{proof}


\bibliographystyle{alpha}


\end{document}